\documentclass[11pt,a4paper]{article}
\usepackage[T1]{fontenc}
\usepackage{lmodern,amsmath,amssymb,amsthm,microtype}
\usepackage[margin=26mm,top=25mm,bottom=23mm]{geometry}
\usepackage{tikz}
\usepackage[font=small,labelfont=bf,labelsep=quad]{caption}
\makeatletter
\def\ps@articlehead{%
  \def\@oddhead{\small\color{ink}\strut The Karpelevi\v{c} theorem by cycles on a torus\hfil\thepage}%
  \let\@evenhead\@oddhead
  \let\@oddfoot\@empty\let\@evenfoot\@empty
  \def\sectionmark##1{\markright{\thesection\quad ##1}}%
  \def\subsectionmark##1{}}
\makeatother
\usetikzlibrary{arrows.meta,calc,decorations.markings}
\definecolor{ink}{gray}{0}
\definecolor{sea}{HTML}{116868}
\definecolor{faint}{HTML}{577276}
\definecolor{slate}{HTML}{283F58}
\tikzset{travel/.style={postaction={decorate},decoration={markings,mark=at position .6 with {\arrow{Stealth[length=2.2mm,width=1.6mm]}}}}}
\newcommand{\step}[1]{\par\smallskip\noindent\textit{#1}\enspace\ignorespaces}
\definecolor{redink}{HTML}{A33E11}
\usepackage[hidelinks]{hyperref}
\hypersetup{pdfauthor={Brecht Verbeken and Vincent Ginis},pdftitle={A proof of the Karpelevi\v{c} theorem by cycles on a torus}}
\newtheorem{theorem}{Theorem}[section]
\newtheorem{lemma}[theorem]{Lemma}
\newtheorem{prop}[theorem]{Proposition}
\newtheorem{cor}[theorem]{Corollary}
\newcommand{\Karp}{Karpelevi\v c}

\newcommand{\R}{\mathbb R}
\newcommand{\Z}{\mathbb Z}
\newcommand{\ii}{\mathrm i}
\newcommand{\ee}{\mathrm e}
\newcommand{\one}{\mathbf 1}
\newcommand{\re}{\operatorname{Re}}
\newcommand{\im}{\operatorname{Im}}
\newcommand{\Arg}{\operatorname{Arg}}
\newcommand{\diag}{\operatorname{diag}}

\newcommand{\calF}{\mathcal F}
\newcommand{\calR}{\mathcal R}

\newcommand{\arxiv}[1]{\href{https://arxiv.org/abs/#1}{arXiv:#1}}
\numberwithin{equation}{section}
\begin{document}

\title{\vspace{-1.3em}A proof of the \Karp\ theorem\\ by cycles on a torus}
\author{Brecht Verbeken\textsuperscript{1,2,*} and Vincent Ginis\textsuperscript{1,2,3}\\[.6em]\parbox{.966\textwidth}{\centering\small \textsuperscript{1}Department of Business Technology and Operations, Data Analytics Laboratory,\\ Vrije Universiteit Brussel (VUB), Pleinlaan 2, 1050 Brussels, Belgium\\[3pt]\textsuperscript{2}imec-SMIT, Vrije Universiteit Brussel, Pleinlaan 9, 1050 Brussels, Belgium\\[3pt]\textsuperscript{3}School of Engineering and Applied Sciences, Harvard University,\\ Cambridge, Massachusetts 02138, USA\\[6pt]\href{mailto:brecht.verbeken@vub.be}{brecht.verbeken@vub.be}\qquad \href{mailto:vincent.ginis@vub.be}{vincent.ginis@vub.be}\\[2pt]\textsuperscript{*}Corresponding author}}
\date{}
\maketitle

\begingroup
\setlength{\leftmargini}{0.5em}
\vspace{-14pt}
\begin{abstract}
\setlength{\baselineskip}{11.4pt}
Fix the order of a stochastic matrix and the argument of an eigenvalue. How large can its modulus be? We give a proof of the \Karp\ theorem by drawing the transitions of a Markov chain on a torus. Grouping disjoint cycles by their winding numbers gives a sum of products for the determinant. We allow the factors to vary subject to bounds on their lengths and weights, retaining the zeros at one and at the reciprocal of the eigenvalue. On every ray that misses the roots of unity of order at most the matrix order, the largest modulus stays the same. At this modulus all choices give the same polynomial, even though the factors can vary. This recovers the characteristic polynomial of every stochastic matrix of least order attaining the bound.
\end{abstract}
\par\smallskip
{\small\noindent\textit{Keywords.} Stochastic matrices, eigenvalues, Karpelevi\v c region, directed cycles, winding numbers.\par
\par}
\endgroup
\enlargethispage{-6.4\baselineskip}

\section{How far can we go on a given ray?}\label{intro}
Consider a Markov chain on five states. We want an eigenvalue of its transition matrix to have argument $8\pi/7$. Can its modulus be one? If not, how near to one can we get?

Let $P$ be the transition matrix of a Markov chain on $n$ states. Thus $P$ is a stochastic matrix of order $n$. Its entries are nonnegative and each row sums to one. For a complex-valued function $v$ on the states, $(P^kv)_i$ is the expected value of $v$ after $k$ steps if we start in state~$i$. If $Pv=zv$ with $v\ne0$ and $z=r\ee^{\ii\theta}$, then $P^kv=r^k\ee^{\ii k\theta}v$. In our example the angle $8\pi/7$ gives four full turns in seven steps. Thus $P^7v=r^7v$. How large can $r^7$ be?

\addtolength{\footskip}{12pt}
In 1938 Kolmogorov asked for the set $\Theta_n$ of all eigenvalues of stochastic matrices of order $n$~\cite[p.~361]{Kar}. An eigenvalue at a smaller order occurs here too. Simply take a direct sum with an identity matrix.

In 1946 Dmitriev and Dynkin~\cite{DD} determined $\Theta_n$ for $n\le5$. They turned the question about matrices into one about polygons. Draw the entries of an eigenvector $v$ in the complex plane and take their convex hull $Q$. A point of $Q$ is a convex combination of the entries, that is, a weighted average with nonnegative weights of sum one. Each row gives one such average,
\[
                        zv_i=\sum_j P_{ij}v_j .
\]
An average of the $v_i$ goes to the same average of the $zv_i$, so $zQ\subseteq Q$. Conversely, if a convex polygon $Q$ with at most $n$ vertices satisfies $Q\ne\{0\}$ and $zQ\subseteq Q$, express the image of each vertex as a convex combination of the vertices. The coefficients give the rows of a stochastic matrix with eigenvalue~$z$.\enlargethispage{1.5\baselineskip}

What happens to a vertex $w$ of largest modulus? Since $zw\in Q$, we have $|z|\le1$. Suppose $|z|=1$. The points $w,zw,\ldots,z^nw$ belong to $Q$ and have the same modulus. A chord between distinct points of the disk of radius $|w|$ lies strictly inside it except at the ends. Thus all these points are vertices. There are at most $n$ vertices, so two points coincide. Cancelling gives $z^q=1$ for some $1\le q\le n$. Conversely, if $z^q=1$, shifting $(1,z,\ldots,z^{q-1})^\top$ one place to the left multiplies it by $z$. The shift is stochastic. For our angle, $\ee^{8\pi\ii/7}$ has order seven. We therefore need at least seven states to reach the circle.

\begingroup
\setlength{\abovedisplayskip}{5pt}\setlength{\belowdisplayskip}{5pt}
\setlength{\abovedisplayshortskip}{2pt}\setlength{\belowdisplayshortskip}{4pt}
\Karp~\cite{Kar} solved Kolmogorov's problem for every $n$ in 1951. For $n\ge4$ the boundary consists of arcs joining the points we have just found on the unit circle. How does one get from one such point to the next?

\subsection*{The arcs between consecutive roots of unity}
We have $\Theta_1=\{1\}$ and $\Theta_2=[-1,1]$. Indeed, a stochastic matrix of order two with first column $(a,b)^\top$ has eigenvalues $1$ and $a-b$. In what follows $n\ge3$.

A point $\ee^{2\pi\ii p/q}$ with $p/q$ reduced has order $q$. Thus, to mark all the directions reaching the circle we list the reduced fractions in $[0,1]$ of denominator at most $n$, in increasing order. This list is the Farey sequence $\calF_n$. We call the other rays \emph{unmarked}. For five states we have
\[
 \calF_5=\left(0,\frac15,\frac14,\frac13,\frac25,\frac12,
                   \frac35,\frac23,\frac34,\frac45,1\right).
\]
Our ray lies between $1/2$ and $3/5$, since $8\pi/7$ amounts to $4/7$ of a turn.

In 1990 \DJ okovi\'c~\cite{Dj} simplified the statement of the theorem by studying the convex hull of the successive powers of a complex number. Seven years later Ito~\cite{Ito} gave one polynomial equation covering all the arcs. The two denominators and the order of the matrix determine the exponents. For our arc of order five, from $1/2$ to $3/5$ of a turn, we get
\[
                 z(z^2-\tau)^2=(1-\tau)^2,\qquad 0\le\tau\le1 .
\]
At $\tau=1$ we see the double root $-1$. At $\tau=0$ we have all five fifth roots of unity. We want to follow a root from $-1$ to $\ee^{6\pi\ii/5}$ and to prove that it stays on the boundary.

In 2017 Johnson and Paparella~\cite{JP} constructed stochastic matrices realising the roots of Ito's polynomials. One might now try to select the root by requiring its argument to lie between the two marked rays.

The following example of Kirkland, Laffey and \v Smigoc~\cite[Example~1.1]{KLS} shows the difficulty. In order twelve the fractions $3/10$ and $1/3$ are consecutive. The equation for this arc is
\[
                    (z^3-\tau)^4=(1-\tau)^4z^2.
\]
At $\tau=1$ the root $\ee^{2\pi\ii/3}$ has multiplicity four. For $\tau$ just below one, two roots enter this sector. Both occur as eigenvalues. We still have to decide which is on the boundary.

\newpage
What if we fix the argument first? In 2020 Kirkland, Laffey and \v Smigoc~\cite[Theorem~1.2]{KLS} used \Karp’s theorem to obtain an equation for the radius. On each ray strictly between consecutive Farey directions it has just one positive solution.

For a direct proof one has to construct matrices, follow a root continuously from one endpoint to the other, and show that this root gives the outermost point of its ray. Munger, Nickerson and Paparella~\cite[Proposition~1.2]{MNP} separated these tasks.

Consider the last step. Take a stochastic matrix having an eigenvalue as far out as possible on a given ray. Where in this matrix can we find the denominators of the two neighbouring fractions? In our earlier paper~\cite{VG} we found them by following the vertices of an invariant polygon until they reached the interior of a side. Here we shall find them by comparing the lengths of cycles.

The convex hull of the entries of an eigenvector still tells us which states can follow one another. We replace the deformation of this polygon by a drawing on a torus. This gives a second result. We can drop the requirement that the factors in the determinant come from a matrix and still obtain the same largest modulus. On an unmarked ray, equality determines the entire polynomial.

\addtolength{\footskip}{-12pt}
\enlargethispage{1.4\baselineskip}
For consecutive fractions $p/q<j/s$ of $\calF_n$ we have
\begin{equation}\label{farey}
                 qj-ps=1,\qquad q+s>n.
\end{equation}
To verify this, start with $0/1,1/1$. Which fraction $x/y$ can first separate $p/q$ and $j/s$? If $qj-ps=1$, the two vectors $(p,q),(j,s)$ form a basis. For $p/q<x/y<j/s$ we have in this basis
\[
 (x,y)=(jy-sx)(p,q)+(qx-py)(j,s).
\]
The two coefficients are positive integers, so $y\ge q+s$. Equality forces both to be one and gives the mediant $(p+j)/(q+s)$. This fraction is reduced since $q(p+j)-p(q+s)=1$. The two new pairs again have determinant one. Going from order $n$ to $n+1$, we insert just this fraction if $q+s=n+1$ and none if $q+s>n+1$. This proves \eqref{farey} by induction.\par\endgroup

\newpage\noindent On the open arcs we use the radial formulation of Kirkland, Laffey and \v Smigoc~\cite[Theorem~1.2]{KLS}.

\begin{theorem}[\Karp]\label{main}
For $n\ge3$ the points of $\Theta_n$ on the ray of argument $\theta$ are precisely $r\ee^{\ii\theta}$ with $0\le r\le R_n(\theta)$.

If $\ee^{\ii\theta}$ is a root of unity of order at most $n$, then $R_n(\theta)=1$. Otherwise choose the ray or its complex conjugate so that the neighbour with smaller denominator comes first. With $\theta$ now denoting the angle of that ray in $(0,2\pi)$, its neighbours in $\calF_n$ satisfy
\[
 \frac pq<\frac{\theta}{2\pi}<\frac js,\qquad q<s .
\]
Put
\begin{equation}\label{AB}
 m=\lfloor n/q\rfloor,\qquad A=q\theta-2\pi p,\qquad
 B=(2\pi j-s\theta)/m .
\end{equation}
Then $R_n(\theta)$ is the unique solution $0<r<1$ of
\begin{equation}\label{radial}
              r^{s/m}\sin A+r^q\sin B=\sin(A+B).
\end{equation}
For $n\ge4$ the boundary consists of the points $R_n(\theta)\ee^{\ii\theta}$. For $n=3$ the region is the closed triangle with vertices the cube roots of unity together with the segment $[-1,-1/2]$.
\end{theorem}

As $P$ has real entries, $z$ and $\bar z$ occur together. Replacing $\theta$ by $2\pi-\theta$ replaces the two fractions by $(s-j)/s$ and $(q-p)/q$. Hence we can put the smaller denominator first. The denominators cannot be equal by \eqref{farey}. We have $s\ge3$, since otherwise $q+s\le3$. Also $mq\ge2$, since $m=n$ if $q=1$. Multiplying the two angles in \eqref{AB} by $s$ and $mq$ cancels the terms in $\theta$ and gives
\[
                         sA+mqB=2\pi .
\]
Thus $2(A+B)<sA+mqB=2\pi$, so $0<A+B<\pi$. The left side of \eqref{radial} increases strictly from zero. At $r=1$ its excess over the right side is $\sin A(1-\cos B)+\sin B(1-\cos A)>0$. Denote the unique solution by $r_*$. For our ray this gives $r_*\simeq0.909201$ and $r_*^7\simeq0.513595$. We still have to show that this is the largest possible factor after seven steps.

\subsection*{The proof by invariant polygons}
Both proofs start with a segment. How does it arise? Divide the five-state equation by $z^5$ for $z\ne0$. For $0<\tau<1$ we get
\[
 (1-\tau z^{-2})^2=(1-\tau)^2z^{-5},\qquad
 T=\frac{1-\tau z^{-2}}{1-\tau}.
\]
Thus $1=\tau z^{-2}+(1-\tau)T$ with $T^2=z^{-5}$. On our ray $z^{-2}$ lies below the real axis. Of the two square roots only the one with argument $\pi/7$ lies above it (Figure~\ref{examplefig}). In general, dividing Ito's equation \eqref{ito} by $z^{s+mq}$ gives $(1-\tau z^{-q})^m=(1-\tau)^m z^{-s}$. Hence $1$ lies on the segment from $z^{-q}$ to some $T$ with $T^m=z^{-s}$. We call such a segment a chord. In general we want the root with argument $B$. How do we arrive at this particular segment starting from an arbitrary matrix?

To recall the polygon argument, take a nonreal $z$ of largest modulus on its ray, with $|z|<1$, and let $N$ be the smallest order at which it occurs. In~\cite{VG} we choose an invariant polygon of $N$ vertices. Consider $N\ge4$. Each vertex goes to the boundary. Since $|z|<1$, following a nonzero vertex from vertex to vertex eventually takes us to the interior of a side. There we have a convex combination of two vertices. Which side, and after how many steps? We answer by deforming the polygon, as \Karp\ did. In the proof of his Theorem~VI he makes the coefficients in the side relations equal before eliminating the vertices~\cite[eq.~(13)]{Kar}.

In~\cite[Theorem~4.1]{VG} we keep the coefficients $\beta_i$ separate. Multiplication along the successive paths eliminates the vertices. Counting the turns along these paths gives a second equality. Take $p/q,j/s$ in $\calF_N$ as in Theorem~\ref{main}, set $m=\lfloor N/q\rfloor$ and put
\[
        T_i=\frac{1-\beta_i z^{-q}}{1-\beta_i},\qquad 0\le\beta_i<1.
\]
With $\Arg$ in $(-\pi,\pi]$ the two equalities become
\[
        \prod_{i=1}^m T_i=z^{-s},\qquad
        \sum_{i=1}^m\Arg T_i=2\pi j-s\theta=mB .
\]
Since $A\le\Arg(z^q-\beta_i)<\pi$, we have $\Arg T_i=\Arg(z^q-\beta_i)-A$. The second equality carries the information lost on taking the product. It gives the average argument $B$ as a real number. All $T_i$ lie on the same line through $1$. If the line has distance $d$ from zero and its nearest point has argument $\nu$, then $|T_i|=d/\cos(\Arg T_i-\nu)$. At fixed mean angle the product of these distances is smallest when all angles agree, since the logarithm of the distance is strictly convex in the angle. Hence
\[
 |z|^{-s/m}=\Big(\prod_i|T_i|\Big)^{1/m}\ge\frac d{\cos(B-\nu)} .
\]
The right side is the distance from zero to the line along the ray at $B$. Moving this endpoint out to distance $|z|^{-s/m}$ can only increase the real crossing of the chord with $z^{-q}$, by \eqref{cross}. This gives \eqref{radial} with $\le$ at order $N$. A separate comparison takes us to order $n$.

\subsection*{The proof by cycles on a torus}
For the upper bound we allow row sums at most one. At the smallest order attaining the largest modulus, every row sums to one and uses at most two consecutive entries in the angular order of the eigenvector (Lemmas~\ref{full} and~\ref{ordered}).

Each entry of the eigenvector gives a point in the complex plane. Number the states in the order of the rays from zero through these points. Put the rows along one rim of a cylinder and the columns in the same order along the other. Draw the possible moves, letting paths share arrows to avoid crossings. Now identify each column with the row used next. The cylinder closes into a torus. For the matrix of arrow weights $M(W)$ we have $\det(I-M(W))=\det(I-WP)$ by \eqref{det}. In each term of the expansion on the left the cycles are disjoint and have the same pair of winding numbers.

Fix a pair of winding numbers. A family of $k$ disjoint cycles contributes $x^k$ times the product of its arrow probabilities. Adding these terms, including $1$ for the empty family, gives a polynomial. Lemma~\ref{factor} gives a direct proof that this counting polynomial has only real zeros and uses the probabilities to locate them. This gives a product of factors $1-tW^a$ with $0\le t\le1$, where $a$ is the number of original indices in a cycle (Proposition~\ref{matrixpoly}). We add the products, counting the constant term once. We can now vary the factors. We keep the zeros $1,1/z$ and allow all lengths up to $n$, with at most $\lfloor n/a\rfloor$ factors per group. This removes the comparison between consecutive orders.

\newpage
Lemma~\ref{two} shows that two groups suffice to attain the largest radius in this larger problem. We can take $b$ equal factors of length $a$ and $d$ equal factors of length $c$. For some $0<u,v<1$ we then have
\[
           (1-uz^{-a})^b+(1-vz^{-c})^d=1,
           \qquad (1-u)^b+(1-v)^d=1 .
\]
If $b,d\ge2$, then $ab,cd\le n$ give $a+c\le n$. Proposition~\ref{push} tells us when a chord using length $a+c$ would give a larger radius. By comparing points on a logarithmic spiral we show that such a chord exists. Thus one of $b,d$ equals one at the maximum (Proposition~\ref{onepower}). We may take $d=1$. Then $v=(1-u)^b$ and
\[
            1=u z^{-a}+(1-u)T,\qquad T^b=z^{-c}.
\]
In the polygon proof we know the root before we compare moduli. Here the comparison itself selects the root and the exponents. Lemma~\ref{compare} gives $a=q$, $c=s$, $b=m$ and $\Arg T=B$ at equality, up to reversing the chord if $m=1$.

\subsection*{What do the two zeros determine?}
Write $D(W)$ for the polynomial obtained by varying the factors. Even in this class the largest radius on an unmarked ray is $r_*$. The factors attaining it need not be unique. Yet by Theorem~\ref{unique} their sum of products is always
\[
                  D(W)=(1-\tau W^q)^m-(1-\tau)^m W^s.
\]
Here $\tau$ is the weight of $z^{-q}$ on the chord of Section~\ref{construction}. For stochastic matrices of least order at least four, this recovers the characteristic polynomial in~\cite[Theorem~6.1]{Toeplitz}. Here we prove the identity without assuming that the factors come from a matrix. We do so by finding the least and greatest possible values of each coefficient separately.

\subsection*{How the proof fits together}
Section~\ref{construction} gives the lower bound. For the upper bound we start at an outermost eigenvalue and follow the steps below.
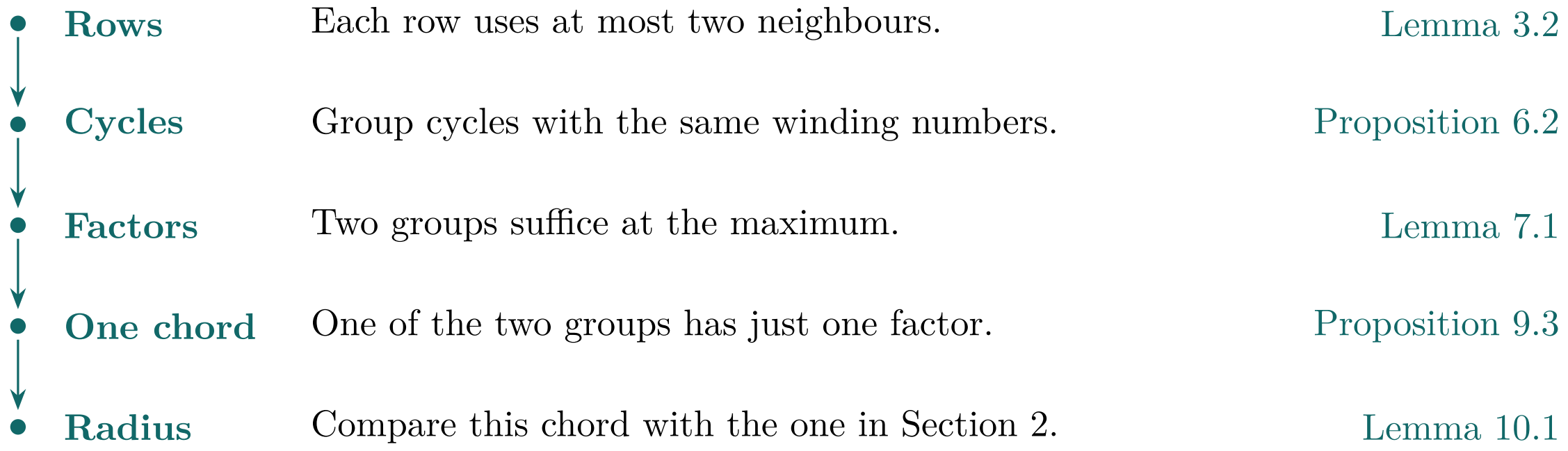
\begin{center}
\begin{tikzpicture}[x=1cm,y=1cm,>=Stealth,font=\small,draw=slate,text=ink,
 box/.style={draw=sea!65,thin,rounded corners=2pt,fill=sea!4,align=center,inner sep=5pt},
 arr/.style={->,sea,semithick}, head/.style={font=\small\bfseries,text=sea},
 rowhead/.style={anchor=west,text=sea,font=\small\bfseries}]
\foreach \h in {0,...,4} {
 \fill[sea] (0,-.96*\h) circle (2.1pt);
}
\foreach \h in {0,...,3} \draw[arr] (0,-.96*\h-.13)--(0,-.96*\h-.80);
\node[rowhead] at (.3,0) {Rows};
\node[rowhead] at (.3,-.96) {Cycles};
\node[rowhead] at (.3,-1.92) {Factors};
\node[rowhead] at (.3,-2.88) {One chord};
\node[rowhead] at (.3,-3.84) {Radius};
\node[anchor=west] at (2.65,0) {Each row uses at most two neighbours.};
\node[anchor=west] at (2.65,-.96) {Group cycles with the same winding numbers.};
\node[anchor=west] at (2.65,-1.92) {Two groups suffice at the maximum.};
\node[anchor=west] at (2.65,-2.88) {One of the two groups has just one factor.};
\node[anchor=west] at (2.65,-3.84) {Compare this chord with the one in Section~\ref{construction}.};
\node[anchor=east,text=sea] at (14.8,0) {Lemma~\ref{ordered}};
\node[anchor=east,text=sea] at (14.8,-.96) {Proposition~\ref{matrixpoly}};
\node[anchor=east,text=sea] at (14.8,-1.92) {Lemma~\ref{two}};
\node[anchor=east,text=sea] at (14.8,-2.88) {Proposition~\ref{onepower}};
\node[anchor=east,text=sea] at (14.8,-3.84) {Lemma~\ref{compare}};
\end{tikzpicture}
\par\smallskip\parbox{.98\linewidth}{\small For Theorem~\ref{unique} we follow the last three steps twice, once at each extreme value of a coefficient.\,\textit{Drawn in TikZ with AI assistance.}}
\end{center}
\newpage

\section{A matrix attaining the proposed radius}\label{construction}
Start the eigenvector with $1,z,\ldots,z^{q-1}$. For the last of these entries we need to write $z^q$ as an average. Try using $1$ as one endpoint. Dividing by $z^q$ asks for a segment from $z^{-q}$ through $1$.

Where does the segment from $U=R\ee^{-\ii x}$ to $T=S\ee^{\ii y}$ meet the real axis? Here $R,S>0$ and $0<x,y<\pi$. For $\lambda U+(1-\lambda)T$ to be real we need $\lambda R\sin x=(1-\lambda)S\sin y$. Solving for $\lambda$ and taking the real part gives
\begin{equation}\label{cross}
    \frac{RS\sin(x+y)}{R\sin x+S\sin y}.
\end{equation}
For our chord $[U,T]$ we want the expression in \eqref{cross} to equal $1$. For $z=r_*\ee^{\ii\theta}$ take
\[
 U=z^{-q}=r_*^{-q}\ee^{-\ii A},\qquad
 T=r_*^{-s/m}\ee^{\ii B}.
\]
Since $mB=2\pi j-s\theta$, we have $T^m=z^{-s}$. Divide the numerator and denominator of \eqref{cross} by $RS$. The condition that the intersection is $1$ becomes
\[
           \sin(A+B)=r_*^{s/m}\sin A+r_*^q\sin B,
\]
which is precisely \eqref{radial}. Writing $1=\tau U+(1-\tau)T$ and multiplying by $z^q$ gives
\begin{equation}\label{make}
 z^q=\tau+(1-\tau)g,\qquad g=z^q T,\qquad g^m=z^{mq-s},
 \qquad \tau=\frac{r_*^q\sin B}{\sin(A+B)}\in(0,1).
\end{equation}

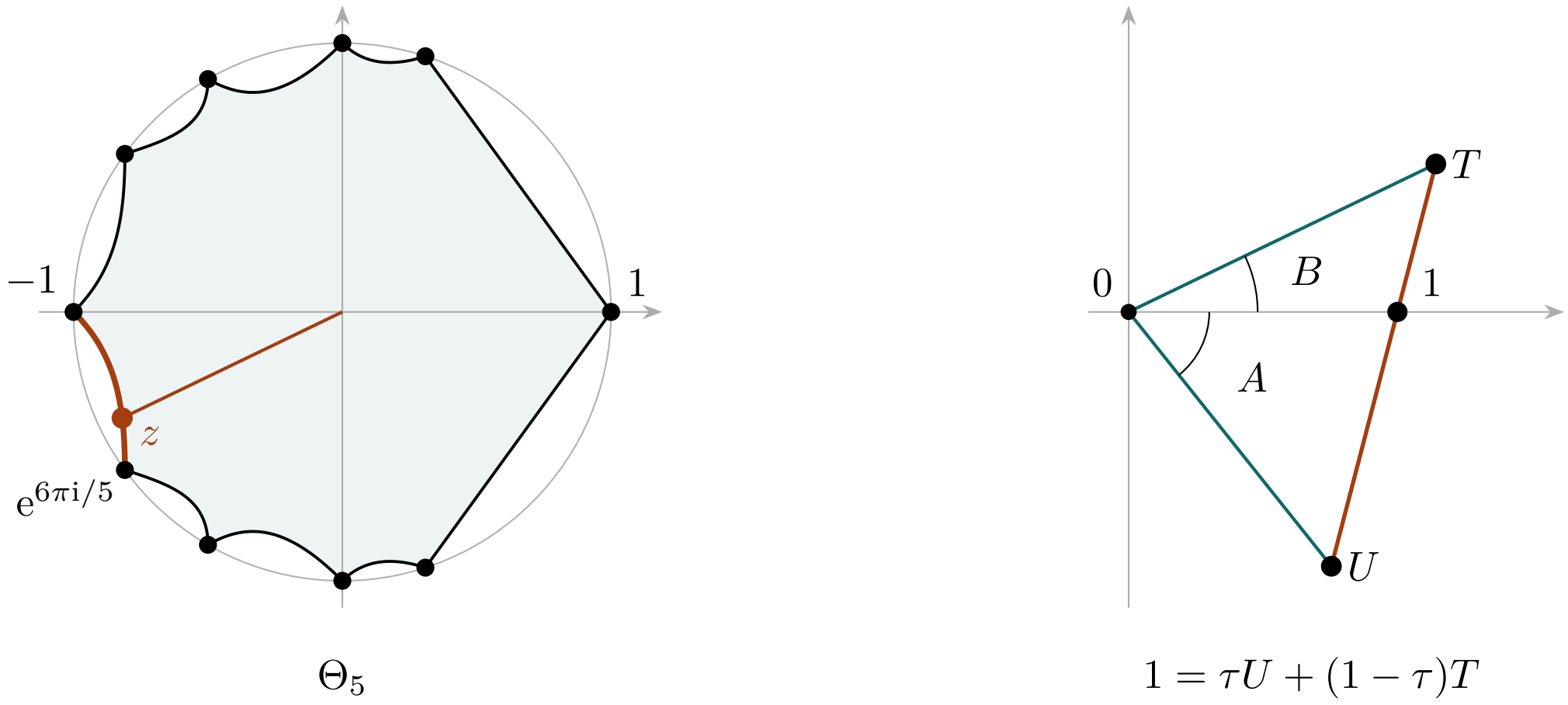
\begin{figure}[ht]
\centering
\begin{tikzpicture}[font=\small,>=Stealth]
\begin{scope}[scale=2.29]
 \draw[thin,gray!60] (0,0) circle (1);
 \filldraw[fill=sea!7,draw=ink,line width=.72pt] plot coordinates {(1.000000,0.000000) (0.977677,0.030725) (0.956288,0.060165) (0.935735,0.088453) (0.915932,0.115709) (0.896802,0.142040) (0.878275,0.167540) (0.860288,0.192297) (0.842783,0.216390) (0.825709,0.239891) (0.809017,0.262866) (0.792662,0.285376) (0.776603,0.307479) (0.760802,0.329228) (0.745220,0.350674) (0.729825,0.371864) (0.714582,0.392845) (0.699459,0.413659) (0.684426,0.434350) (0.669453,0.454959) (0.654508,0.475528) (0.639564,0.496097) (0.624591,0.516706) (0.609558,0.537398) (0.594435,0.558212) (0.579192,0.579192) (0.563797,0.600382) (0.548215,0.621828) (0.532414,0.643577) (0.516355,0.665681) (0.500000,0.688191) (0.483308,0.711166) (0.466234,0.734667) (0.448729,0.758759) (0.430742,0.783517) (0.412215,0.809017) (0.393085,0.835347) (0.373282,0.862604) (0.352729,0.890892) (0.331340,0.920332) (0.309017,0.951057)
(0.309017,0.951057) (0.299864,0.948162) (0.290866,0.945476) (0.282014,0.942992) (0.273301,0.940707) (0.264717,0.938615) (0.256256,0.936714) (0.247911,0.935001) (0.239675,0.933472) (0.231542,0.932127) (0.223505,0.930963) (0.215558,0.929980) (0.207696,0.929177) (0.199912,0.928553) (0.192202,0.928110) (0.184560,0.927848) (0.176981,0.927768) (0.169460,0.927874) (0.161991,0.928166) (0.154570,0.928649) (0.147191,0.929327) (0.139850,0.930203) (0.132541,0.931284) (0.125261,0.932576) (0.118002,0.934085) (0.110762,0.935821) (0.103533,0.937791) (0.096311,0.940008) (0.089091,0.942483) (0.081866,0.945229) (0.074630,0.948263) (0.067377,0.951601) (0.060100,0.955265) (0.052792,0.959278) (0.045445,0.963665) (0.038051,0.968459) (0.030600,0.973694) (0.023081,0.979412) (0.015484,0.985662) (0.007795,0.992502) (0.000000,1.000000)
(0.000000,1.000000) (-0.012924,0.987245) (-0.025535,0.975134) (-0.037861,0.963628) (-0.049928,0.952692) (-0.061761,0.942295) (-0.073382,0.932411) (-0.084813,0.923013) (-0.096074,0.914080) (-0.107184,0.905592) (-0.118162,0.897531) (-0.129027,0.889882) (-0.139795,0.882631) (-0.150484,0.875767) (-0.161112,0.869280) (-0.171694,0.863162) (-0.182248,0.857407) (-0.192791,0.852011) (-0.203340,0.846972) (-0.213914,0.842288) (-0.224531,0.837962) (-0.235211,0.833997) (-0.245975,0.830398) (-0.256845,0.827175) (-0.267844,0.824338) (-0.278998,0.821902) (-0.290337,0.819886) (-0.301891,0.818311) (-0.313696,0.817205) (-0.325791,0.816601) (-0.338222,0.816540) (-0.351042,0.817072) (-0.364312,0.818258) (-0.378104,0.820171) (-0.392505,0.822904) (-0.407621,0.826573) (-0.423581,0.831325) (-0.440551,0.837349) (-0.458741,0.844895) (-0.478430,0.854298) (-0.500000,0.866025)
(-0.500000,0.866025) (-0.500601,0.846470) (-0.502217,0.829258) (-0.504638,0.813897) (-0.507718,0.800035) (-0.511351,0.787411) (-0.515460,0.775829) (-0.519985,0.765135) (-0.524881,0.755205) (-0.530114,0.745942) (-0.535654,0.737265) (-0.541481,0.729105) (-0.547577,0.721406) (-0.553928,0.714120) (-0.560524,0.707205) (-0.567356,0.700626) (-0.574417,0.694351) (-0.581702,0.688352) (-0.589208,0.682605) (-0.596933,0.677087) (-0.604873,0.671779) (-0.613028,0.666663) (-0.621399,0.661722) (-0.629984,0.656941) (-0.638783,0.652304) (-0.647799,0.647799) (-0.657031,0.643412) (-0.666480,0.639131) (-0.676147,0.634944) (-0.686032,0.630839) (-0.696137,0.626804) (-0.706461,0.622829) (-0.717003,0.618901) (-0.727765,0.615009) (-0.738743,0.611141) (-0.749936,0.607287) (-0.761343,0.603433) (-0.772959,0.599568) (-0.784780,0.595680) (-0.796801,0.591757) (-0.809017,0.587785)
(-0.809017,0.587785) (-0.809093,0.568640) (-0.809322,0.550014) (-0.809702,0.531875) (-0.810236,0.514191) (-0.810923,0.496934) (-0.811766,0.480077) (-0.812767,0.463594) (-0.813927,0.447460) (-0.815250,0.431652) (-0.816739,0.416149) (-0.818398,0.400929) (-0.820232,0.385972) (-0.822246,0.371258) (-0.824446,0.356770) (-0.826839,0.342488) (-0.829432,0.328395) (-0.832233,0.314475) (-0.835251,0.300709) (-0.838498,0.287082) (-0.841983,0.273577) (-0.845720,0.260178) (-0.849723,0.246867) (-0.854008,0.233630) (-0.858591,0.220449) (-0.863492,0.207306) (-0.868734,0.194185) (-0.874339,0.181067) (-0.880336,0.167933) (-0.886756,0.154764) (-0.893632,0.141537) (-0.901005,0.128232) (-0.908920,0.114823) (-0.917427,0.101285) (-0.926585,0.087588) (-0.936464,0.073701) (-0.947143,0.059589) (-0.958715,0.045212) (-0.971290,0.030524) (-0.984999,0.015474) (-1.000000,0.000000)
(-1.000000,0.000000) (-0.984999,-0.015474) (-0.971290,-0.030524) (-0.958715,-0.045212) (-0.947143,-0.059589) (-0.936464,-0.073701) (-0.926585,-0.087588) (-0.917427,-0.101285) (-0.908920,-0.114823) (-0.901005,-0.128232) (-0.893632,-0.141537) (-0.886756,-0.154764) (-0.880336,-0.167933) (-0.874339,-0.181067) (-0.868734,-0.194185) (-0.863492,-0.207306) (-0.858591,-0.220449) (-0.854008,-0.233630) (-0.849723,-0.246867) (-0.845720,-0.260178) (-0.841983,-0.273577) (-0.838498,-0.287082) (-0.835251,-0.300709) (-0.832233,-0.314475) (-0.829432,-0.328395) (-0.826839,-0.342488) (-0.824446,-0.356770) (-0.822246,-0.371258) (-0.820232,-0.385972) (-0.818398,-0.400929) (-0.816739,-0.416149) (-0.815250,-0.431652) (-0.813927,-0.447460) (-0.812767,-0.463594) (-0.811766,-0.480077) (-0.810923,-0.496934) (-0.810236,-0.514191) (-0.809702,-0.531875) (-0.809322,-0.550014) (-0.809093,-0.568640) (-0.809017,-0.587785)
(-0.809017,-0.587785) (-0.796801,-0.591757) (-0.784780,-0.595680) (-0.772959,-0.599568) (-0.761343,-0.603433) (-0.749936,-0.607287) (-0.738743,-0.611141) (-0.727765,-0.615009) (-0.717003,-0.618901) (-0.706461,-0.622829) (-0.696137,-0.626804) (-0.686032,-0.630839) (-0.676147,-0.634944) (-0.666480,-0.639131) (-0.657031,-0.643412) (-0.647799,-0.647799) (-0.638783,-0.652304) (-0.629984,-0.656941) (-0.621399,-0.661722) (-0.613028,-0.666663) (-0.604873,-0.671779) (-0.596933,-0.677087) (-0.589208,-0.682605) (-0.581702,-0.688352) (-0.574417,-0.694351) (-0.567356,-0.700626) (-0.560524,-0.707205) (-0.553928,-0.714120) (-0.547577,-0.721406) (-0.541481,-0.729105) (-0.535654,-0.737265) (-0.530114,-0.745942) (-0.524881,-0.755205) (-0.519985,-0.765135) (-0.515460,-0.775829) (-0.511351,-0.787411) (-0.507718,-0.800035) (-0.504638,-0.813897) (-0.502217,-0.829258) (-0.500601,-0.846470) (-0.500000,-0.866025)
(-0.500000,-0.866025) (-0.478430,-0.854298) (-0.458741,-0.844895) (-0.440551,-0.837349) (-0.423581,-0.831325) (-0.407621,-0.826573) (-0.392505,-0.822904) (-0.378104,-0.820171) (-0.364312,-0.818258) (-0.351042,-0.817072) (-0.338222,-0.816540) (-0.325791,-0.816601) (-0.313696,-0.817205) (-0.301891,-0.818311) (-0.290337,-0.819886) (-0.278998,-0.821902) (-0.267844,-0.824338) (-0.256845,-0.827175) (-0.245975,-0.830398) (-0.235211,-0.833997) (-0.224531,-0.837962) (-0.213914,-0.842288) (-0.203340,-0.846972) (-0.192791,-0.852011) (-0.182248,-0.857407) (-0.171694,-0.863162) (-0.161112,-0.869280) (-0.150484,-0.875767) (-0.139795,-0.882631) (-0.129027,-0.889882) (-0.118162,-0.897531) (-0.107184,-0.905592) (-0.096074,-0.914080) (-0.084813,-0.923013) (-0.073382,-0.932411) (-0.061761,-0.942295) (-0.049928,-0.952692) (-0.037861,-0.963628) (-0.025535,-0.975134) (-0.012924,-0.987245) (-0.000000,-1.000000)
(-0.000000,-1.000000) (0.007795,-0.992502) (0.015484,-0.985662) (0.023081,-0.979412) (0.030600,-0.973694) (0.038051,-0.968459) (0.045445,-0.963665) (0.052792,-0.959278) (0.060100,-0.955265) (0.067377,-0.951601) (0.074630,-0.948263) (0.081866,-0.945229) (0.089091,-0.942483) (0.096311,-0.940008) (0.103533,-0.937791) (0.110762,-0.935821) (0.118002,-0.934085) (0.125261,-0.932576) (0.132541,-0.931284) (0.139850,-0.930203) (0.147191,-0.929327) (0.154570,-0.928649) (0.161991,-0.928166) (0.169460,-0.927874) (0.176981,-0.927768) (0.184560,-0.927848) (0.192202,-0.928110) (0.199912,-0.928553) (0.207696,-0.929177) (0.215558,-0.929980) (0.223505,-0.930963) (0.231542,-0.932127) (0.239675,-0.933472) (0.247911,-0.935001) (0.256256,-0.936714) (0.264717,-0.938615) (0.273301,-0.940707) (0.282014,-0.942992) (0.290866,-0.945476) (0.299864,-0.948162) (0.309017,-0.951057)
(0.309017,-0.951057) (0.331340,-0.920332) (0.352729,-0.890892) (0.373282,-0.862604) (0.393085,-0.835347) (0.412215,-0.809017) (0.430742,-0.783517) (0.448729,-0.758759) (0.466234,-0.734667) (0.483308,-0.711166) (0.500000,-0.688191) (0.516355,-0.665681) (0.532414,-0.643577) (0.548215,-0.621828) (0.563797,-0.600382) (0.579192,-0.579192) (0.594435,-0.558212) (0.609558,-0.537398) (0.624591,-0.516706) (0.639564,-0.496097) (0.654508,-0.475528) (0.669453,-0.454959) (0.684426,-0.434350) (0.699459,-0.413659) (0.714582,-0.392845) (0.729825,-0.371864) (0.745220,-0.350674) (0.760802,-0.329228) (0.776603,-0.307479) (0.792662,-0.285376) (0.809017,-0.262866) (0.825709,-0.239891) (0.842783,-0.216390) (0.860288,-0.192297) (0.878275,-0.167540) (0.896802,-0.142040) (0.915932,-0.115709) (0.935735,-0.088453) (0.956288,-0.060165) (0.977677,-0.030725) (1.000000,-0.000000)} -- cycle;
 \draw[gray!65,thin,->] (-1.13,0)--(1.19,0);
 \draw[gray!65,thin,->] (0,-1.1)--(0,1.14);
 \draw[redink,line width=1.4pt] plot coordinates {(-1.000000,0.000000) (-0.984999,-0.015474) (-0.971290,-0.030524) (-0.958715,-0.045212) (-0.947143,-0.059589) (-0.936464,-0.073701) (-0.926585,-0.087588) (-0.917427,-0.101285) (-0.908920,-0.114823) (-0.901005,-0.128232) (-0.893632,-0.141537) (-0.886756,-0.154764) (-0.880336,-0.167933) (-0.874339,-0.181067) (-0.868734,-0.194185) (-0.863492,-0.207306) (-0.858591,-0.220449) (-0.854008,-0.233630) (-0.849723,-0.246867) (-0.845720,-0.260178) (-0.841983,-0.273577) (-0.838498,-0.287082) (-0.835251,-0.300709) (-0.832233,-0.314475) (-0.829432,-0.328395) (-0.826839,-0.342488) (-0.824446,-0.356770) (-0.822246,-0.371258) (-0.820232,-0.385972) (-0.818398,-0.400929) (-0.816739,-0.416149) (-0.815250,-0.431652) (-0.813927,-0.447460) (-0.812767,-0.463594) (-0.811766,-0.480077) (-0.810923,-0.496934) (-0.810236,-0.514191) (-0.809702,-0.531875) (-0.809322,-0.550014) (-0.809093,-0.568640) (-0.809017,-0.587785)};
 \foreach \a in {0,72,90,120,144,180,216,240,270,288} \fill[ink] (\a:1) circle (0.95pt);
 \draw[redink,thick] (0,0)--(-0.819162,-0.394488);
 \fill[redink] (-0.819162,-0.394488) circle (1.12pt) node[below right,xshift=2pt,inner sep=2pt] {$z$};
 \node[above left] at (-1,0) {$-1$};\node[below left,inner sep=2pt] at (216:1) {$\ee^{6\pi\ii/5}$};
 \node[above right] at (1,0) {$1$};
 \node at (0,-1.36) {$\Theta_5$};
\end{scope}
\begin{scope}[xshift=6.7cm,scale=2.29]
 \draw[gray!65,thin,->] (-.15,0)--(1.62,0);
 \draw[gray!65,thin,->] (0,-1.1)--(0,1.14);
 \draw[sea,thick] (0.754239,-0.945786)--(0,0)--(1.143035,0.550457);
 \draw[redink,line width=1pt] (0.754239,-0.945786)--(1.143035,0.550457);
 \fill[ink] (0,0) circle (.85pt) node[above left] {$0$};
 \fill[ink] (1,0) circle (1.07pt) node[above right,xshift=2pt] {$1$};
 \fill[ink] (0.754239,-0.945786) circle (1.1pt) node[right] {$U$};
 \fill[ink] (1.143035,0.550457) circle (1.1pt) node[right] {$T$};
 \draw[ink,thin] (.30,0) arc(0:-51.428571:.30);
 \draw[ink,thin] (.48,0) arc(0:25.714286:.48);
 \node at (-28:.52) {$A$};
 \node at (13:.68) {$B$};
 \node at (.68,-1.36) {$1=\tau U+(1-\tau)T$};
\end{scope}
\end{tikzpicture}
\caption{Left, the arc from $-1$ to $\ee^{6\pi\ii/5}$ meets the ray at $4/7$ of a turn in $z$. Right, the chord from $U=z^{-2}$ to the square root $T$ of $z^{-5}$ at angle $\pi/7$ passes through $1$.\,\textit{Drawn in TikZ with AI assistance.}}\label{examplefig}
\end{figure}

Consider again the ray through $\ee^{8\pi\ii/7}$ for $n=5$. The two fractions $1/2,3/5$ give $q=2$, $s=5$, $m=2$ and
\[
  A=2(8\pi/7)-2\pi=2\pi/7,\qquad
  B=\bigl(6\pi-5(8\pi/7)\bigr)/2=\pi/7.
\]
Here $\tau\simeq0.367893$ (Figure~\ref{examplefig}). For each entry $w$ we put on the list we need a row expressing $zw$ as an average of entries. Start with $1$. Its image is $z$, so add $z$. Now \eqref{make} writes $z^2$ as an average of $1$ and $g$. Start a second list with $g$ and then its image $gz$. At the ends of the two lists we have, by \eqref{make} and $g^2=z^{-1}$,
\[
 z^2=\tau+(1-\tau)g,\qquad gz^2=\tau g+(1-\tau)z^{-1}.
\]
The only entry still needed is $z^{-1}$. Multiplication by $z$ sends it back to $1$, so five entries suffice. Reading the two convex combinations in rows two and four gives
\[
 \begin{pmatrix}
 0&1&0&0&0\\
 \tau&0&1-\tau&0&0\\
 0&0&0&1&0\\
 0&0&\tau&0&1-\tau\\
 1&0&0&0&0
 \end{pmatrix}
 \begin{pmatrix}1\\z\\g\\gz\\z^{-1}\end{pmatrix}
 = z\begin{pmatrix}1\\z\\g\\gz\\z^{-1}\end{pmatrix}.
\]

We use the graph construction of Johnson and Paparella~\cite[Theorem~3.2]{JP}, with the same return probability $\tau$ in each block. This is the case $\beta_i=\tau$ of the construction in~\cite[Theorem~5.3]{VG}. We give the entries of an eigenvector directly. Kirkland and \v Smigoc~\cite{KS} study the converse question of which stochastic matrices have a given reduced Ito polynomial as their characteristic polynomial.

The example suggests grouping the entries of $v$ in lists of length $q$. To use \eqref{make} at the end of each list we take
\[
           g^i,\ g^iz,\ \ldots,\ g^i z^{q-1},\qquad 0\le i<m .
\]
Assign a state to each position, keeping equal entries separate. Except at the last entry, move one place to the right with probability one. At the end of list $i$ return to $g^i$ with probability $\tau$ and go to $g^{i+1}$ with probability $1-\tau$, as \eqref{make} requires. This also covers lists of length one.

The last destination is $g^m=z^{mq-s}$. If $mq\ge s$, it lies in the first list by $mq-s\le n-s<q$. Otherwise add $s-mq$ states $z^{mq-s},\ldots,z^{-1}$ with successive moves of probability one ending at $1$. The order is $\max(mq,s)\le n$.

For $0<\lambda<1$ the matrix $\lambda P$ has the eigenvalue $\lambda z$ we want. How can we restore the row sums? Sending the missing weight $1-\lambda$ in every row to state one adds the same number to each entry of the image. With $\one$ the column of ones and $e_1$ the first coordinate vector, this gives
\[
         Q=\lambda P+(1-\lambda)\one e_1^\top .
\]
Assume $Pv=zv$ with $z\ne1$. The matrix $Q$ is stochastic. We have $Q\one=\one$ and $Qv=\lambda zv+(1-\lambda)v_1\one$. Since $\one,v$ belong to different eigenvalues of $P$, they are independent. The matrix of $Q$ on their span in this basis is
\[
        \begin{pmatrix}1&(1-\lambda)v_1\\0&\lambda z\end{pmatrix}.
\]
It has eigenvalue $\lambda z$. This also applies to the marked points other than $1$. The real interval follows from $\Theta_2=[-1,1]$.

From now on we fix an unmarked ray, so $\ee^{\ii j\theta}\ne1$ for $1\le j\le n$. How far can we get with just one cyclic shift $C$ of order $n$? For $\omega=\ee^{2\pi\ii/n}$ we have $Cv=\omega v$ with $v=(1,\omega,\ldots,\omega^{n-1})^\top$. Hence $\sum_{j=0}^{n-1}p_j C^j$ has eigenvalue $\sum_{j=0}^{n-1}p_j\omega^j$ for any probability weights $p_j$. These fill the regular $n$-gon, which contains the disk of radius $\cos(\pi/n)$.

\newpage
\section{Ordering the rows}\label{rows}
We want to replace the weights of one row without changing its value on the eigenvector. The new weights may have sum less than one. A nonnegative matrix with row sums at most one is called substochastic. We still have $|z|\le1$ by considering an entry of largest modulus in $Pv=zv$.

Among substochastic matrices of order at most $n$, take an eigenvalue $z$ of greatest modulus on our ray. Choose a matrix $P$ of smallest order $N$ attaining it. Thus even if we cannot increase $|z|$, it will suffice for a contradiction to remove one state while retaining $z$. These choices exist by compactness, since $\det(zI-P)=0$ is a closed condition. By Section~\ref{construction}, $|z|\ge\cos(\pi/n)>0$.

\begin{lemma}\label{full}
Fix $n\ge3$ and an unmarked ray. Among substochastic matrices of order at most $n$, let $z$ be an eigenvalue of greatest modulus on the ray. Let $N$ be the smallest order attaining $z$. Every substochastic matrix $P$ of order $N$ with eigenvalue $z$ is stochastic and irreducible. Here irreducibility means that steps $i\to j$ with $P_{ij}>0$ allow us to go from any index to any other.
\end{lemma}

\begin{proof}
Let $P$ be any such matrix. Draw an arrow from $i$ to $j$ whenever $P_{ij}>0$. If some index cannot reach all the others, put that index and all indices it reaches last. No arrow leaves this set. In this order
\[
              P=\begin{pmatrix}P_1&*\\0&P_2\end{pmatrix}.
\]
Both diagonal blocks are substochastic. Since $\det(zI-P)$ is the product of the two diagonal determinants, one of the smaller blocks has eigenvalue $z$. This contradicts the choice of $N$.

Suppose that some row sum is strictly less than one. If every row had this property, we could multiply $P$ by a factor slightly larger than one. Can we spread the deficit? For a positive column $w$ the similar matrix $D^{-1}PD$, with $D=\diag(w)$, has row sums $(Pw)_i/w_i$. Thus we want $Pw<w$.

Put $e=\one-P\one\ge0$. Every index can reach an index with $e_i>0$ in at most $N-1$ steps. For a path of length $j$ from $i$ to $k$ with $e_k>0$ we have $(P^je)_i\ge (P^j)_{ik}e_k>0$. Adding over the possible lengths gives
\[
            \one-P^N\one=\sum_{j=0}^{N-1}P^je>0
\]
entry by entry. The deficit is now present in every row of $P^N$. But passing to $P^N$ replaces $z$ by $z^N$, generally on a different ray. To return to a single step, factor the difference,
\[
 \one-P^N\one=(I-P)\underbrace{(\one+P\one+\cdots+P^{N-1}\one)}_{w}.
\]
Thus $w>0$ and $Pw<w$, as required. The similarity preserves $z$. Multiplication by a number slightly greater than one now increases its modulus and keeps every row sum below one, a contradiction.
\end{proof}\newpage

The row for state $i$ writes $zv_i$ as a weighted average. We now show that the direction of $zv_i$ determines the only entries that can have positive weight.

\begin{lemma}\label{ordered}
For $n\ge3$ fix an unmarked ray of angle $\theta$. Let $z$ have greatest modulus on it among eigenvalues of substochastic matrices of order at most $n$. Let $P$ be any such matrix of least order $N$ with eigenvalue $z$ and take $Pv=zv$, $v\ne0$. The entries of $v$ are nonzero with distinct arguments. Order them by increasing argument $\phi_i$ in a single turn, permuting rows and columns of $P$ accordingly. Read indices modulo $N$ and put $\phi_{i+N}=\phi_i+2\pi$. All gaps $\phi_{j+1}-\phi_j$ are smaller than $\pi$. Choose $j_i$ by
\[
         \phi_{j_i}\le\phi_i+\theta<\phi_{j_i+1}.
\]
Then $P_{i,j_i}=1-h_i$ and $P_{i,j_i+1}=h_i$ for some $0\le h_i<1$, with zero elsewhere. The $j_i$ are nondecreasing, $j_{i+N}=j_i+N$, and the $h_i$ increase strictly while $j_i$ stays fixed.
\end{lemma}

\begin{proof}
First suppose $v_i=\sum_{j\ne i}a_jv_j$ with $a_j\ge0$ and $\sum a_j\le1$. In every row $k\ne i$ we then have
\[
              zv_k=\sum_{j\ne i}(P_{kj}+P_{ki}a_j)v_j.
\]
The coefficients still have sum at most one. The shortened vector cannot be zero since then $v_i$ would also be zero. We have found a smaller substochastic matrix having eigenvalue $z$, a contradiction. A zero entry could be deleted in this way. Of two entries on one ray we could delete one of smaller or equal modulus, and of three different collinear entries we could delete the middle one. In particular all arguments are distinct.

The entries cannot lie on one line through zero. Otherwise all their real linear combinations would lie on this line, whereas $zv_i$ would lie off it since $z$ is nonreal. Could they all lie in a closed half plane through zero? Their projections on the inward normal would be nonnegative and some positive. Try therefore to find a positive probability row $\mu$ with $\mu v=0$. If $\mu P=\mu$, then $\mu v=\mu Pv=z\mu v$, which does the job. Such a row is called stationary. To find one, average the rows $e_1^\top P^k$ for $0\le k<L$ and take a converging subsequence as $L\to\infty$. Multiplication by $P$ changes the average by $(e_1^\top P^L-e_1^\top)/L$, which tends to zero. A positive entry of $\mu$ gives positivity at all indices reachable from it, so $\mu>0$. Thus $\mu v=0$ with all weights positive. A gap of at least $\pi$ would place all the points on one side of a line through zero, with at least one off the line. Their perpendicular components could then have no strictly positive weighted average equal to zero.

Which entries in row $i$ have positive weight? If $zv_i$ were interior to the convex hull of the entries, we could express $(1+\varepsilon)zv_i$ as a convex combination and divide the weights by $1+\varepsilon$. Lemma~\ref{full} rules out this smaller row sum. Thus $zv_i$ is on a supporting line. A weighted average can lie on this line only when every point used lies on it. The deletion argument makes each entry a vertex. Since the origin is interior, the order along the boundary agrees with the angular order. Thus the line contains just one vertex or two consecutive vertices in angular order.

If a row uses just one vertex, its direction is the left endpoint of the chosen half-open interval and we have $h_i=0$. Otherwise the direction of the combination lies strictly between the two directions since their gap is less than $\pi$. The $j_i$ therefore increase weakly and repeat with the stated shift. On a given side put $w(h)=(1-h)v_j+h v_{j+1}$. For $h<h'$ we have
\[
  \im\big(\overline{w(h)}w(h')\big)
       =(h'-h)\im(\overline{v_j}v_{j+1})>0 .
\]
Thus the argument increases strictly along the side, and so do the weights $h_i$ as the directions $\phi_i+\theta$ increase.
\end{proof}\newpage

\section{Drawing the rows on a torus}\label{network}
\begin{figure}[htbp]
\centering
\begin{tikzpicture}[font=\small,>=Stealth]
\begin{scope}[x=1.8cm,y=1cm]
\foreach \i in {1,2,3}{
 \draw[->,faint,shorten >=3pt] (\i,0)--(1,2.58);
 \draw[->,sea,shorten >=3pt] (\i,0)--(3,2.58);
 \fill[slate] (\i,0) circle (1.7pt) node[below=2pt] {$\i$};
}
\fill[slate] (1,2.58) circle (1.8pt) node[above] {$j$};
\fill[slate] (3,2.58) circle (1.8pt) node[above] {$j+1$};
\node at (2,-.92) {Direct arrows};
\end{scope}
\draw[->,faint] (6.2,1.3)--(7.5,1.3);
\begin{scope}[xshift=7.3cm,x=1.74cm,y=1cm]
\foreach \i in {1,2,3}{
 \draw[->,slate,shorten >=2pt] (\i,0)--(\i,1.15);
 \draw[->,faint,shorten >=3pt] (\i,1.15)--(.7,2.58);
 \fill[slate] (\i,0) circle (1.7pt) node[below=2pt] {$\i$};
 \fill[slate] (\i,1.15) circle (1.7pt) node[below right,xshift=1pt,yshift=-1pt,inner sep=1.2pt] {$c_\i$};
}
\foreach \i/\q in {1/{1/2},2/{2/3}}
 \draw[->,sea,thick,shorten >=2pt] (\i,1.15)--node[below=2pt,font=\footnotesize] {$\q$} (\i+1,1.15);
\draw[->,sea,thick,shorten >=2pt] (3,1.15)--node[right] {$3/4$} (3.3,2.58);
\fill[slate] (.7,2.58) circle (1.8pt) node[above] {$j$};
\fill[slate] (3.3,2.58) circle (1.8pt) node[above] {$j+1$};
\node at (2,-.92) {Paths with the same probabilities};
\end{scope}
\end{tikzpicture}
\caption{The three probabilities of reaching $j+1$ are $1/4,1/2,3/4$ in both drawings. The first is $(1/2)(2/3)(3/4)$ on the right. At each $c_i$ the remaining probability goes to $j$.\,\textit{Drawn in TikZ with AI assistance.}}\label{chain}
\end{figure}
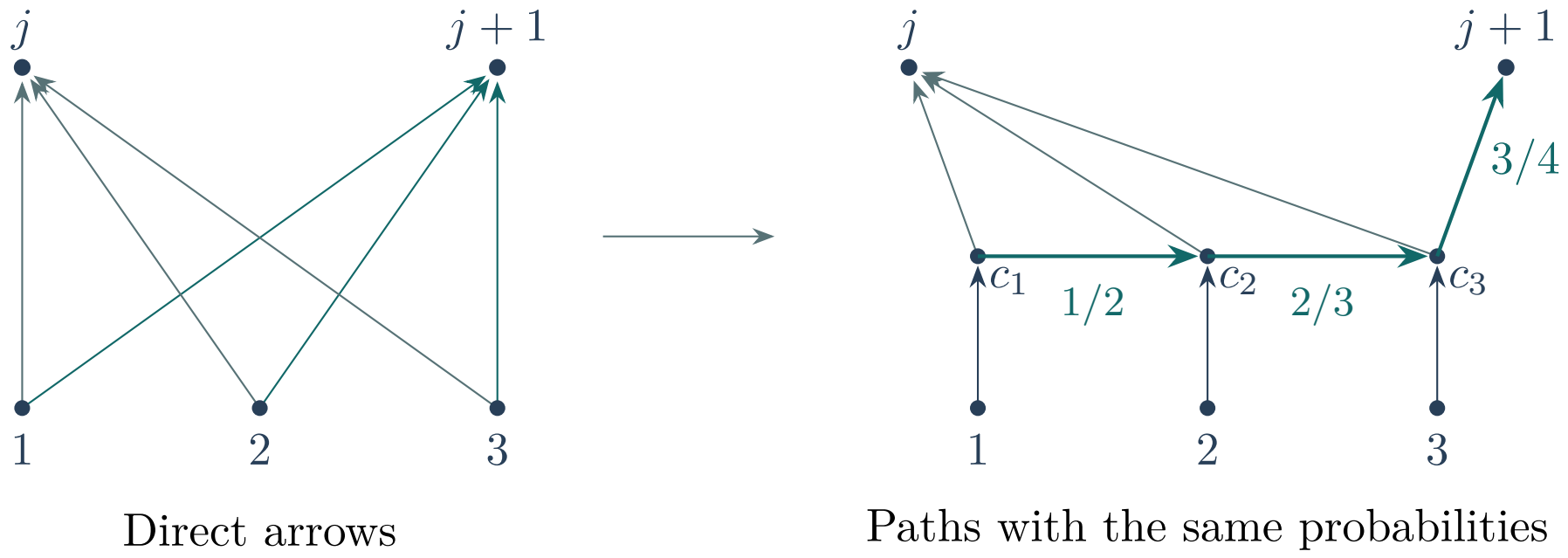

Place the rows along a line and the columns in the same order above them. Even two rows using both $j$ and $j+1$ force a crossing if we draw straight arrows. Figure~\ref{chain} shows how to share part of the journey to $j+1$.

For a group of rows $l,\ldots,u$ with $j_i=j$, introduce a new vertex $c_i$ for each row and an arrow of weight one from $i$ to $c_i$. From $c_i$ we either go to $j$ or move one place to the right, with probability
\[
             d_i=\begin{cases}h_i/h_{i+1}&\text{if }l\le i<u,\\ h_u&\text{if }i=u\end{cases}
\]
for the move to the right. From $c_u$ this move takes us to $j+1$. The arrow to $j$ has weight $1-d_i$. To arrive at $j+1$ from $c_i$ with $i<u$, we first have to move to $c_{i+1}$. The probability we want from there is $h_{i+1}$. We therefore want $d_i h_{i+1}=h_i$. Within a group the $h_i$ strictly increase, so the denominators are positive, even if $h_l=0$. Lemma~\ref{ordered} gives $0\le d_i\le1$, and the product $d_i\cdots d_u$ is $h_i$. We omit arrows of weight zero.

\begingroup\setlength{\abovedisplayskip}{5pt}\setlength{\belowdisplayskip}{5pt}\setlength{\abovedisplayshortskip}{2pt}\setlength{\belowdisplayshortskip}{4pt}
\enlargethispage{1.45\baselineskip}
Use a whole line of copies of our indices. Put index $i$ at $(i,0)$ and its copy at $(i,1)$, with $c_i$ halfway between them. The relation $j_{i+N}=j_i+N$ makes every group finite. We may choose a period beginning at a group boundary, even if a group contained both indices $N$ and $1$ in the original numbering. Draw the arrows by straight segments as in Figure~\ref{chain}. Within each group the arrows to $j$ meet only at $j$, and only the rightmost new vertex can have an arrow to $j+1$. Between groups the starting points and the target intervals occur in the same order. Take two arrows from the middle line to the top with starting positions $i<i'$ and endpoints $k\le k'$. At a fraction $t$ of the way up, their horizontal separation is
\[
                  (1-t)(i'-i)+t(k'-k)>0,\qquad 0<t<1.
\]
This holds for all translates. Any crossing on the torus would therefore give one in the plane.

Why a torus? The labels are cyclic, so horizontal translation by $N$ changes nothing. And a column reached in one step is the row used next. Thus we identify the two copies of $i$ at heights zero and one. These two identifications turn a rectangle into a torus. To follow a path on it we simply repeat the drawing with periods $(N,0)$ and $(0,1)$.
\par\endgroup
\newpage\enlargethispage{1.2\baselineskip}

Take rows one and two in Figure~\ref{chain}. Their probabilities of reaching $j+1$ are $h_1=1/4$ and $h_2=1/2$. Their minor on columns $j,j+1$ is
\[
           (1-h_1)h_2-h_1(1-h_2)=h_2-h_1=\tfrac14 .
\]
Can we read this difference as a positive weight? To use both columns by disjoint paths the first path has to avoid $c_2$, already used by the second. It therefore takes the arrow to $j$ of weight $1-h_1/h_2$. The second path reaches $j+1$ with probability $h_2$. The product $(1-h_1/h_2)h_2$ is precisely the minor. We check the full determinant next.

Let $D$ be the matrix of weights from the new vertices to the original indices, and $L$ the matrix of weights between new vertices. To count steps, mark each departure from an original index by a factor $W$. Every completed step has one such departure, irrespective of how long we stay among the new vertices. List the original indices first and then the $c_i$ in the same order. The matrix of all arrows becomes
\[
                 M(W)=\begin{pmatrix}0&WI\\D&L\end{pmatrix}.
\]
Condition on the first move from $c_i$. A direct exit contributes $D$ and a move along the chain followed by the remaining journey contributes $LP$. Thus $P=D+LP$. The chains have fewer than $N$ moves, so $L^N=0$ and $P=(I-L)^{-1}D$. The following block row operation eliminates the upper right block.
\[
 \begin{pmatrix}I&W(I-L)^{-1}\\0&I\end{pmatrix}
 \begin{pmatrix}I&-WI\\-D&I-L\end{pmatrix}
 =\begin{pmatrix}I-WP&0\\-D&I-L\end{pmatrix}.
\]
Taking determinants gives
\begin{equation}\label{det}
          \det(I-M(W))=\det(I-L)\det(I-WP)=\det(I-WP).
\end{equation}
Indeed, ordering the new vertices within each group makes $L$ strictly upper triangular.

In a term of $\det(I-M(W))$ each row selects one column and each column is selected once. A diagonal $1$ leaves the vertex unused. On the other vertices each selected arrow is followed by the arrow leaving its endpoint. The arrows therefore give disjoint directed cycles. Here we stop each cycle at the first return to its starting vertex, and choosing a different starting vertex does not give a new term. Conversely, each family of such cycles with no common vertices gives one term.

A cycle has two lengths here. Let $\ell$ count its arrows and $a$ its visits to original indices. It contributes $(-1)^{\ell-1}(-1)^\ell W^a=-W^a$ times the product of its probabilities. The first sign is that of the cyclic permutation. Only departures from original indices carry $W$.

Follow a cycle without folding the plane back onto the torus. Suppose we finish $a$ strips higher and $p$ periods to the right. Its \emph{winding vector} is $(a,p)$, vertical count first. Each step from one original index to the next gains one strip and supplies one $W$. Thus $a>0$ is precisely the exponent of $W$.

\begin{figure}[htbp]
\centering
\begin{tikzpicture}[font=\small,>=Stealth,line join=round]
\begin{scope}[x=.91cm,y=1.38cm]
\fill[sea!5] (0,0) rectangle (5,2);
\foreach \x in {0,5} \draw[faint,densely dashed] (\x,-.12)--(\x,2.13);
\foreach \y in {0,1,2}{
 \draw[faint!65] (-.15,\y)--(6.38,\y);
 \foreach \x in {0,...,6}\fill[faint!55] (\x,\y) circle (.85pt);
}
\foreach \x/\q in {0/1,1/3,2/5,3/2,4/4,5/1,6/3} \node[below=1.7pt] at (\x,0) {$\q$};
\foreach \x/\y/\q in {0/0/1,1/0/3,3/1/2,4/1/4,5/2/1,6/2/3}
 \fill[slate] (\x,\y) circle (1.7pt);
\foreach \x/\y/\q in {3/1/2,4/1/4,5/2/1,6/2/3}
 \node[above left=1.3pt,inner sep=1pt,fill=white] at (\x,\y) {$\q$};
\foreach \x/\y/\u in {0/0/3,3/1/5}
 \draw[travel,sea,line width=1.15pt] (\x,\y)--(\u,\y+1);
\foreach \x/\y/\u in {1/0/4,4/1/6}
 \draw[travel,redink,dashed,line width=.95pt] (\x,\y)--(\u,\y+1);
\node at (3,-.67) {$(2,1)\qquad(2,1)$};
\end{scope}
\begin{scope}[xshift=7.6cm,x=.426cm,y=.552cm]
\foreach \x in {0,10}\fill[sea!5] (\x,0) rectangle (\x+5,5);
\foreach \x in {0,5,10,15}\draw[faint,densely dashed] (\x,-.12)--(\x,5.17);
\foreach \y in {0,...,5}{
 \draw[faint!60] (-.2,\y)--(15.27,\y);
 \foreach \x in {0,...,15}\fill[faint!45] (\x,\y) circle (.65pt);
}
\foreach \k in {0,...,4} \draw[travel,slate,line width=1.1pt] (3*\k,\k)--(3*\k+3,\k+1);
\foreach \x/\y/\q in {0/0/1,3/1/2,6/2/3,9/3/4,12/4/5,15/5/1}{
 \fill[slate] (\x,\y) circle (1.7pt);
 \node[above left,inner sep=1.6pt,fill=white] at (\x,\y) {$\q$};
}
\foreach \x in {0,5,10,15} \node[below=1pt,font=\footnotesize] at (\x,0) {$\x$};
\node at (7.5,-1.675) {$(5,3)$};
\end{scope}
\end{tikzpicture}
\caption{The repeated drawing for five states. An arrow takes us to the next original index. The short returns on the left rise two strips in one period. The return on the right rises five strips in three periods. The scale below it counts positions.\,\textit{Drawn in TikZ with AI assistance.}}\label{trace}
\end{figure}
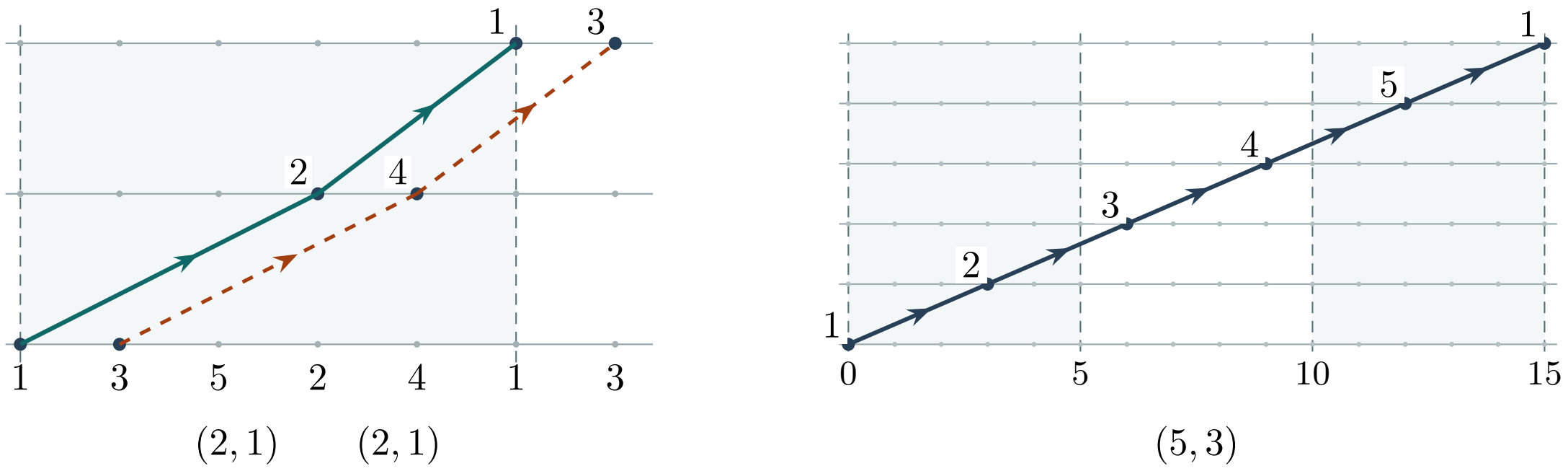

Return to the matrix of Section~\ref{construction}. The five entries of its eigenvector $1,z,g,gz,z^{-1}$ have arguments $0,8\pi/7,3\pi/7,11\pi/7,6\pi/7$, respectively. Place their labels in the order $1,3,5,2,4$ at horizontal positions $0,1,2,3,4$ and repeat. Which copy of state $1$ do we reach from state $2$? The angle advances from $8\pi/7$ to $16\pi/7$, between $2\pi$ and $2\pi+3\pi/7$. These are positions $5$ and $6$, so we return to $1$ at position $5$. In Figure~\ref{trace}, read $1\to2\to1$ as $(0,0)\to(3,1)\to(5,2)$. The endpoint is a copy of the starting point. The other short return has the same vector $(2,1)$. The five-step return reaches $(15,5)$ and has vector $(5,3)$.

Each of the short cycles contributes $-\tau W^2$. They are disjoint, so we may take either, both or neither. The five-cycle meets both of them and contributes $-(1-\tau)^2W^5$ on its own. These are all the cycles, as we see by inspecting rows two and four. Thus
\[
              \det(I-WP)=(1-\tau W^2)^2-(1-\tau)^2 W^5 .
\]

\section{Two facts about closed curves}\label{curves}
Why did the two short cycles occur in one product? The returns in Figure~\ref{trace} suggest two restrictions. If we go twice round the short return we repeat a vertex. Could a different, simple cycle have vector $(4,2)$? And could two disjoint cycles have vectors $(2,1)$ and $(3,1)$? Each attempt forces an intersection.

\begin{lemma}\label{paths}
Let $f,g$ be continuous plane paths. Suppose $f$ starts to the left of every point of $g$ and ends to the right of every point of $g$. If $g$ starts below all of $f$ and ends above all of $f$, with all inequalities strict, the paths meet.
\end{lemma}

\begin{proof}
Suppose the paths miss each other and use the parameter interval $[0,1]$ for each. The complex number
\[
                       F(s,t)=f(s)-g(t)
\]
is then nonzero everywhere on the square. We compare its angle along the two edge paths from $(0,0)$ to $(1,1)$. First we justify that we can choose this angle continuously on the whole square, allowing values outside $(-\pi,\pi]$.

Let $\varepsilon>0$ be the minimum of $|F|$. Divide the segment from $(0,0)$ to $(s,t)$ into $k$ equal pieces. By uniform continuity we can choose $k$, independently of $(s,t)$, so that successive values $u,v$ of $F$ satisfy $|u-v|<\varepsilon$. Then $|v/u-1|<1$, so $v/u$ has an angle in $(-\pi/2,\pi/2)$ depending continuously on the endpoint. Add these angles to a fixed angle of $F(0,0)$. The product of all successive quotients is $F(s,t)/F(0,0)$. Thus the sum really is an angle of $F(s,t)$. The number of pieces is fixed, and each summand depends continuously on $(s,t)$. So does the sum.

At $(0,0)$ choose the angle in $(\pi/2,\pi)$. Along the bottom of the parameter square $g(0)$ stays below all of $f$, so $F$ has positive imaginary part. Along the right side $f(1)$ stays to the right of $g$, so $F$ has positive real part. At $(1,0)$ the angle therefore belongs to $(0,\pi/2)$ and at $(1,1)$ to $(-\pi/2,0)$. If we go along the left side and then the top, $F$ points first to the left and then downwards. At $(0,1)$ the angle belongs to $(\pi,3\pi/2)$ and stays in $(\pi,2\pi)$ along the top. At $(1,1)$ the vector points downwards and to the right, so the angle now belongs to $(3\pi/2,2\pi)$. This contradicts the single choice of angle.
\end{proof}

A closed curve need not follow arrows. Start at any copy of its initial point in the plane. On a sufficiently short interval the curve stays in a disk that has disjoint copies. Follow it in the copy containing the current point. Uniform continuity allows finitely many such intervals, even along a seam. If the endpoint differs from the start by $(pN,a)$, its winding vector is $(a,p)$.

A closed curve is simple if only the starting point is repeated when it closes. An integer vector is primitive if its coordinates have no common divisor greater than one. Thus $(2,1)$ is primitive and $(4,2)$ is not.

\begin{lemma}\label{wind}
The nonzero winding vector of a simple closed curve on the torus is primitive. For two disjoint simple closed curves with nonzero winding vectors, these vectors agree up to sign.
\end{lemma}

\begin{proof}
Draw the first curve repeatedly, continuing in the next rectangle each time. This gives a path $f$ defined for all real $t$ with $f(t+1)=f(t)+v$, where $v$ is the translation corresponding to its winding vector. For winding vector $(a,p)$ we have $v=(pN,a)$. A common divisor $m>1$ would make $v/m$ a period of the grid. We shall compare $f$ with this shorter translate. Rotate the drawing, including the grid, so that $v$ points to the right. The height of $f$ now has period one. Take the horizontal strip between its least and greatest heights.

Every path crossing this strip from strictly below to strictly above meets $f$. Indeed, the crossing path has bounded horizontal range on its compact parameter interval. A sufficiently long piece of $f$ extends beyond that range at both ends. Apply Lemma~\ref{paths}.

Suppose $v=mu$ with $m\ge2$ an integer and $u$ a period of the tiling. The translate $f+u$ cannot meet $f$. An intersection would give $f(s)=f(t)+u$. Simplicity on the torus forces $s-t\in\Z$, so $u=(s-t)v$, which contradicts $u=v/m$.

Yet $u$ is horizontal. The translate touches both edges of the strip. Take a piece between a lowest and a highest point, in either direction. Extend the ends vertically out of the strip. These extensions miss $f$ since the endpoints already miss it. This would cross the strip without meeting $f$. If its height is constant, a vertical segment through any point of $f+u$ gives the same contradiction.

If the translation for the second curve has a vertical component, enough repetitions of that curve cross the strip, after reversing the direction if necessary. Thus the winding vectors are parallel. If a primitive integer vector $(a,p)$ has a real multiple $(ca,cp)$ with integer entries, then $c$ is an integer. Indeed, the Euclidean algorithm gives integers $i,j$ with $ia+jp=1$. Then $c=i(ca)+j(cp)$. Primitivity of both vectors gives $c=\pm1$.
\end{proof}

\section{The factors belonging to one winding vector}\label{cycles}
In the determinant of the enlarged graph we can now group the terms without ambiguity. Each cycle is simple, and the cycles of a term are disjoint. Their first winding numbers are positive. Lemma~\ref{wind} therefore gives the same pair $\gamma=(a,p)$ for all of them. In particular $(4,2)$ is impossible, as is the combination $(2,1),(3,1)$.

Fix one such vector $\gamma$. For a set $A$ of arrows let $w(A)$ be the product of their weights, leaving out the factors $W$. We identify a family of disjoint directed cycles with its set of arrows and write $k(A)$ for the number of cycles. Put
\[
 P_\gamma(x)=\sum_A w(A)x^{k(A)},\qquad G_\gamma(x)=P_\gamma(-x),
\]
where the sum is over families whose cycles all have vector $\gamma$. Include the empty family with weight one. Since a family of $k$ such cycles contributes $(-1)^k W^{ak}$ times its weight, we have
\begin{equation}\label{groups}
 \det(I-WP)=1+\sum_{\gamma=(a,p)}\bigl(G_\gamma(W^a)-1\bigr).
\end{equation}
The subtraction of $1$ in each summand leaves just one copy of the empty family.

There are two questions about $G_\gamma$. Why are the zeros real, and where do they lie? The first assertion follows also from Pylyavskyy~\cite{Pyl}. We prove it directly and answer the second question with the outgoing probabilities.

\begin{lemma}\label{factor}
Fix $\gamma=(a,p)$ in \eqref{groups}. All zeros of $G_\gamma$ belong to $[1,\infty)$. More precisely,
\[
     G_\gamma(x)=\prod_{\nu=1}^{m_\gamma}(1-t_{\gamma\nu}x),
 \qquad 0<t_{\gamma\nu}\le1,\qquad m_\gamma\le\lfloor N/a\rfloor .
\]
\end{lemma}

\begin{proof}
A nonreal zero of $P_\gamma$ would come with its conjugate. We want to use both zeros to get a sum of absolute squares equal to zero. A product of two copies of $P_\gamma$ counts pairs of families. To compare two families we first arrange for their difference to consist of disjoint curves.

\step{Splitting a vertex.}If two families enter a vertex by different arrows and also leave by different arrows, cancelling the common arrows leaves four ends there. We want only two.

Split each vertex $v$ into two vertices $v_{\rm in},v_{\rm out}$ joined by an arrow of weight one from $v_{\rm in}$ to $v_{\rm out}$. Let the old arrows arrive at $v_{\rm in}$ and leave from $v_{\rm out}$. At an original index the arrows arrive from below and leave above. At $c_i$ they arrive from below or from the left and leave upwards or to the right. Thus the incoming ends are consecutive around a small disk about the vertex, as are the outgoing ends. We can make the change inside this disk without introducing a crossing.

Every cycle through $v$ now uses the new arrow. Contracting the new arrows gives back the original cycles. The correspondence preserves disjointness, weights and winding vectors.

Let $H$ denote the split graph or any graph obtained from it by deleting vertices and their incident arrows. Define $F_H$ by the same sum as $P_\gamma$, using the families in $H$. Thus $F_H=P_\gamma$ before any deletion and $F_H=1$ if no cycle of vector $\gamma$ remains.

Call a set of arrows balanced if at each vertex as many of them arrive as leave. In $H$ each vertex has at most one incoming arrow or at most one outgoing arrow. Thus at each vertex used by a balanced set exactly one arrow arrives and one leaves. The set consists of disjoint directed cycles.

If their total winding vector is $j\gamma$ for some integer $j$, how many cycles are there? A total of zero gives the empty family since every directed cycle has positive first coordinate. Otherwise $j>0$ and by Lemma~\ref{wind} all the cycles have the same primitive vector. Their number is therefore the greatest common divisor of the coordinates of $j\gamma$. This gives $j$ cycles, each of vector $\gamma$.

\step{The difference of two families.}Take two families $A,B$ counted by $F=F_H$. Erase their common arrows and reverse the remaining arrows of $B$. We call this the difference of $A$ and $B$. At each vertex as many arrows arrive as leave, since a common arrow would have contributed once in each direction. If both families use the vertex, they share an arrow there. Hence at most two arrows remain at any vertex. The difference consists of disjoint simple closed curves.

Their total winding vector is $(k(A)-k(B))\gamma$. Indeed, for each arrow in the repeated drawing we can record the increase in height and the horizontal increase divided by $N$. The sums along a closed curve give its winding vector. Reversing an arrow changes both signs and the contributions of the common arrows cancel. By Lemma~\ref{wind},
\[
 k(A)-k(B)=\#\{\text{curves of vector }\gamma\}
                      -\#\{\text{curves of vector }-\gamma\}.
\]
If one of these curves occurs, all nonzero vectors are $\pm\gamma$. Otherwise the nonzero vectors, if any, are parallel to one another in a direction different from that of $\gamma$. Their sum is then zero.

\step{Exchanging arrows.}Take each simple closed curve $C$ of vector $\pm\gamma$ in the underlying undirected graph once, in the direction giving $\gamma$. Write $C_+$ for the arrows followed forwards and $C_-$ for those followed backwards. If $C_+$ were empty, going round $C$ the other way would give a directed cycle of vector $-\gamma$. Let $F_C^+$ be the part of $F$ coming from families using all the arrows of $C_+$ and none of $C_-$. Interchange the signs to define $F_C^-$.

Figure~\ref{switch} illustrates the exchange. We draw $\gamma$ horizontally and mark translates by a prime. Each thick segment belongs to both families. The thin solid segments belong to $A$ alone and the dashed ones to $B$ alone.
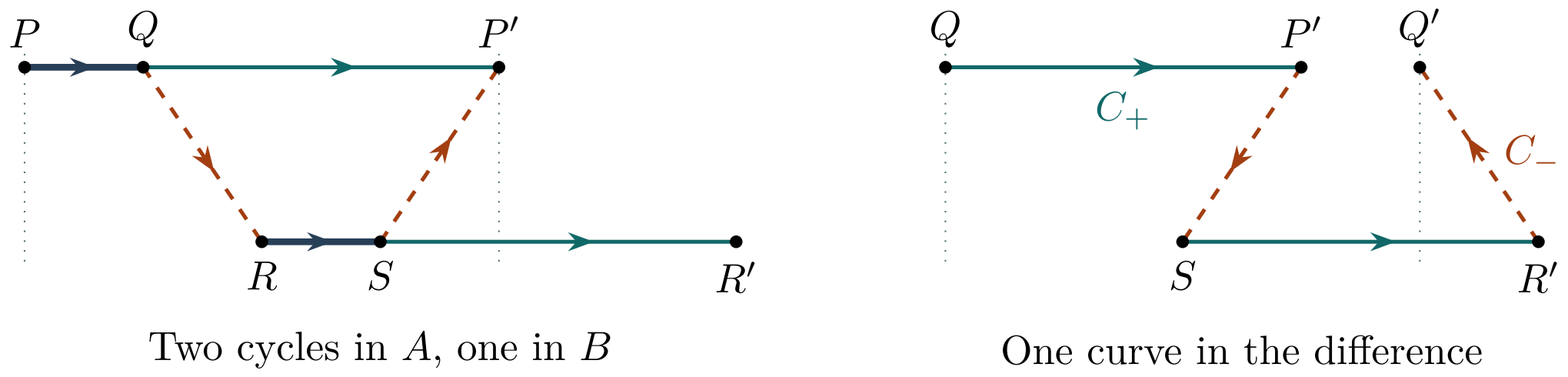
\begin{figure}[htbp]
\centering
\begin{tikzpicture}[x=1.02cm,y=1cm,font=\small,>=Stealth]
\tikzset{go/.style={sea,line width=.95pt,travel},back/.style={redink,dashed,line width=.95pt,travel},both/.style={slate,line width=1.65pt,travel}}
\begin{scope}
\draw[faint,dotted] (0,-.17)--(0,1.67) (4,-.17)--(4,1.67);
\draw[both] (0,1.5)--(1,1.5);
\draw[go] (1,1.5)--(4,1.5);
\draw[both] (2,0)--(3,0);
\draw[go] (3,0)--(6,0);
\draw[back] (1,1.5)--(2,0);
\draw[back] (3,0)--(4,1.5);
\foreach \x/\q in {0/P,1/Q,4/P'} \fill (\x,1.5) circle (1.55pt) node[above=1pt] {$\q$};
\foreach \x/\q in {2/R,3/S,6/R'} \fill (\x,0) circle (1.55pt) node[below=1pt] {$\q$};
\node at (3,-.93){Two cycles in $A$, one in $B$};
\end{scope}
\begin{scope}[xshift=6.9cm]
\draw[faint,dotted] (1,-.17)--(1,1.67) (5,-.17)--(5,1.67);
\draw[go] (1,1.5)--node[below=2pt] {$C_+$} (4,1.5);
\draw[back] (4,1.5)--(3,0);
\draw[go] (3,0)--(6,0);
\draw[back] (6,0)--node[right=2pt] {$C_-$} (5,1.5);
\foreach \x/\q in {1/Q,4/P',5/Q'} \fill (\x,1.5) circle (1.55pt) node[above=1pt] {$\q$};
\foreach \x/\q in {3/S,6/R'} \fill (\x,0) circle (1.55pt) node[below=1pt] {$\q$};
\node at (3.5,-.93){One curve in the difference};
\end{scope}
\end{tikzpicture}
\caption{In $A$ follow the two horizontal paths. In $B$ follow $P,Q,R,S,P^\prime$. Cancel $PQ$ and $RS$ and reverse the two dashed arrows. On the right $Q,P^\prime,S,R^\prime,Q^\prime$ makes one turn. Replacing $C_-$ by $C_+$ turns $B$ into $A$.\,\textit{Drawn in TikZ with AI assistance.}}\label{switch}
\end{figure}

Take a family of $k$ cycles counted by $F_C^-$ and replace $C_-$ by $C_+$. Why do we obtain one more cycle? To check balance at a vertex, subtract the number of arrows arriving from the number leaving. Removing an arrow has the same effect on this difference as adding its reverse. Thus the change at each vertex is zero, since we go once round $C$. The set stays balanced and its total winding vector increases from $k\gamma$ to $(k+1)\gamma$. This gives $k+1$ cycles of vector $\gamma$. Conversely, starting with $k$ cycles counted by $F_C^+$, the reverse exchange gives a balanced set of total vector $(k-1)\gamma$, possibly the empty set. Thus the exchange is a bijection. Since we omitted arrows of weight zero,
\[
 F_C^+(x)=\lambda_C x F_C^-(x),\qquad
 \lambda_C=\frac{w(C_+)}{w(C_-)}>0,\qquad w(\varnothing)=1.
\]

For $C$ to occur with a plus sign, $A$ has to use precisely $C_+$ on the curve and $B$ precisely $C_-$. Every such $A$ can be paired with every such $B$. All the arrows of $C$ then occur in the difference in the chosen direction. They account for both arrows at each vertex of $C$, so $C$ is a whole component, however the families meet elsewhere. For a minus sign we interchange $A$ and $B$.

\step{Counting a marked curve.}Try the count in Figure~\ref{switch}. We have $k(A)=2$, $k(B)=1$. Mark the curve in their difference with sign $+1$. In the reverse order its sign is $-1$. If we use $x$ for every cycle, the two contributions $w(A)w(B)x^3$ and $-w(A)w(B)x^3$ cancel. Give the second family its own variable $y$. We now get
\[
             w(A)w(B)(x^2y-xy^2)=(x-y)w(A)w(B)xy .
\]
Divide by $x-y$ and put $y=\bar x$ for nonreal $x$. What remains is $w(A)w(B)|x|^2$.

Does this work for every pair? Take $A$ and the empty family. There are two marks, and apart from $2w(A)$ we get $(x^2-y^2)/(x-y)=x+y$. This is $-2$ at $x=-1+2\ii$, $y=\bar x$.

Count triples $(A,B,C)$, with $C$ a marked curve of sign $+$ or $-$ in the difference. Fixing $C$ first gives two independent choices, hence a product. Fixing $A,B$ first gives the multiplier $k(A)-k(B)$. Write $DF(x)=xF'(x)$, since this multiplies each monomial by its degree. Counting in the two orders and using the exchange gives
\begin{equation}\label{mark}
\begin{aligned}
 DF(x)F(y)-F(x)DF(y)
 &=\sum_{A,B}(k(A)-k(B))w(A)w(B)x^{k(A)}y^{k(B)}\\
 &=\sum_C\bigl(F_C^+(x)F_C^-(y)-F_C^-(x)F_C^+(y)\bigr)\\
 &=(x-y)\sum_C\lambda_C F_C^-(x)F_C^-(y).
\end{aligned}
\end{equation}
We include even the pairs with $k(A)=k(B)$. Their signed marks cancel, whereas omitting these pairs in advance could restrict the choice of $B$ given $A$.

\step{Excluding a nonreal zero.}Suppose $F_H(\xi)=0$ for some nonreal $\xi$. Take $x=\xi$ and $y=\bar\xi$ in \eqref{mark}. The coefficients are real, so $F_H(\bar\xi)=0$. Dividing by $\xi-\bar\xi$ gives
\[
                 0=\sum_C\lambda_C |F_C^-(\xi)|^2 .
\]
Thus $F_C^-(\xi)=0$ for every $C$. Since $F_H\ne1$, we can choose a directed cycle $C$ of vector $\gamma$ in $H$. Now $C_-=\varnothing$, so $F_C^-$ counts the families using no arrow of $C$. They also avoid every vertex of $C$, since two directed cycles through the same vertex share an arrow. Hence
\[
                      F_{H-V(C)}(\xi)=F_C^-(\xi)=0.
\]
Deleting the vertices of $C$ preserves the zero $\xi$. Repeating this until no cycle of vector $\gamma$ remains would give a zero of the constant polynomial $1$, a contradiction.

\step{Locating the real zeros.}Thus $G_\gamma(x)=P_\gamma(-x)$ has only real zeros. To locate them, return to the graph of Section~\ref{network}. Choose one outgoing arrow at each vertex independently, with the original probabilities. A family $A$ occurs with probability $w(A)$, irrespective of any additional cycles. The coefficient of $x^k$ in $P_\gamma$ is therefore the expected number of families of $k$ cycles of vector $\gamma$. Let $K$ count all cycles of this vector present. They are disjoint since each vertex has only one outgoing arrow. Hence the coefficient is $\mathbb E\binom Kk$. Expanding $(1-x)^K$ gives
\[
             G_\gamma(x)=\mathbb E(1-x)^K>0\quad(x<1,\ x\in\R).
\]
List the zeros $\xi_1,\ldots,\xi_{m_\gamma}$ of $G_\gamma$ with their multiplicities. Each $\xi_\nu$ is at least one. Since $G_\gamma(0)=1$, we obtain the stated factorisation with $t_{\gamma\nu}=1/\xi_\nu$. Each cycle uses $a$ original indices, so at most $\lfloor N/a\rfloor$ disjoint cycles can occur.
\end{proof}

The two-variable argument in \eqref{mark} was suggested by the identities of Bencs~\cite{Ben} for independent sets. His argument for claw-free graphs also uses conjugate zeros and vertex deletion.

There is another proof that $P_\gamma$ has only negative real zeros. We can apply the assertion about slice polynomials in the paragraph immediately following Theorem~1.1 of Pylyavskyy~\cite[p.~2]{Pyl}. A perfect matching is a set of edges meeting each vertex exactly once. Colour the out-vertices of the split graph black and the in-vertices white. The new edges of weight one form a perfect matching $M_0$. A family of cycles gives a perfect matching $M$ by taking the old arrows on the cycles and the edges of $M_0$ at the unused vertices. This correspondence preserves weights. To reverse it, orient the edges from black to white and form $M-M_0$ by erasing the common edges and reversing those left from $M_0$. At each used vertex this reverses the new edge and gives precisely the passage from the in-vertex to the out-vertex. Hence the height of $M$ relative to $M_0$ is the total winding vector of the family. On the line $\Z\gamma$ the first occupied height is zero and height $j\gamma$ counts families of $j$ cycles of vector $\gamma$. The sum of the matching weights at height $j\gamma$ is the coefficient of $x^j$ in $P_\gamma$. Thus $P_\gamma$ is the slice polynomial on this line. The argument with random outgoing arrows gives the further inequality $\xi_\nu\ge1$ for the zeros of $G_\gamma$.

\begin{prop}\label{matrixpoly}
Fix $n\ge3$ and an unmarked ray. Suppose $z$ has largest modulus on this ray among eigenvalues of substochastic matrices of order at most $n$, and $P$ has least order among such matrices with eigenvalue $z$. Then
\[
 \det(I-WP)=1+\sum_i\bigl(G_i(W^{a_i})-1\bigr),\qquad
 G_i(X)=\prod_{\nu=1}^{\lfloor n/a_i\rfloor}(1-t_{i\nu}X),
\]
for a finite list of lengths $1\le a_i\le n$ and numbers $0\le t_{i\nu}\le1$. The list may repeat lengths and can be taken to contain every length from $1$ to $n$. The polynomial vanishes at $1$ and at $1/z$.
\end{prop}

\begin{proof}
Let $N$ be the order of $P$. Lemmas~\ref{full} and~\ref{ordered} allow us to draw the rows as in Section~\ref{network}. By \eqref{det} and \eqref{groups} there is one product for each winding vector $(a,p)$. Give it its own index $i$ and put $a_i=a$. By Lemma~\ref{factor} it has at most $\lfloor N/a_i\rfloor\le\lfloor n/a_i\rfloor$ factors with weights in $(0,1]$. We can fill unused positions with factors of weight zero and add a product equal to $1$ for any missing length. These operations leave the determinant unchanged. Finally $P\one=\one$ by Lemma~\ref{full}, and $Pv=zv$ for some $v\ne0$. Thus $I-P$ and $I-P/z$ are singular.
\end{proof}

\section{How many groups do we need?}\label{opt}
How much of the matrix do we still need? By Proposition~\ref{matrixpoly} the lengths and the number of factors satisfy simple bounds. We keep these bounds and the two zeros $1,1/z$, and let the weights vary. Any upper bound for $|z|$ in this larger class will hold for the matrix we started with.

Take one group for each vector $(a,p)$ in \eqref{groups}. Its length $a$ counts the original indices in one cycle. Add a group for each missing length from $1$ to $n$. We may include extra copies of any of these lengths. Fix this finite list and write $a_i$ for the length of group $i$. Use separate parameters even when two lengths agree. Put
\[
 G_i(X)=\prod_{\nu=1}^{\lfloor n/a_i\rfloor}(1-t_{i\nu}X),
 \qquad 0\le t_{i\nu}\le1.
\]
We allow zero parameters so as to include shorter products. In place of $\det(I-WP)$ we now have the polynomial
\[
 D(W)=1-\sum_i\bigl(1-G_i(W^{a_i})\bigr)=1+\sum_{\ell=1}^n D_\ell W^\ell.
\]
Let $z=r\ee^{\ii\theta}$ and $Z=1/z$. We maximise $r>0$ subject to $D(1)=D(Z)=0$, or equivalently
\begin{equation}\label{conditions}
 \sum_i(1-G_i(1))=1,\qquad
 \sum_i(1-G_i(Z^{a_i}))=1 .
\end{equation}
Every group from the matrix in Section~\ref{rows} fits, since $\lfloor N/a_i\rfloor\le\lfloor n/a_i\rfloor$. Set unused parameters to zero. This proves just the direction we need. The maximum in the larger class, once we know it exists, bounds the matrix radius from above and is at least $\cos(\pi/n)$. We never have to construct a matrix for an arbitrary solution.

If we start with a list containing each length but too few copies of some length to accommodate this matrix, append the missing copies. Any solution on the shorter list extends to the longer one by putting zero in all the new groups. This leaves $D$ unchanged. Thus an upper bound and an identity at equality for the longer list also apply to the shorter one. We work first with a list containing the groups of the matrix.

To find the radius it suffices to find one choice of parameters attaining it. To recover the polynomial we shall also ask how large and how small a given coefficient can be at this radius.

\begin{lemma}\label{two}
There is a largest radius in \eqref{conditions}. We can attain it by taking $b$ copies of one number $u$ in a group of length $a$ and $d$ copies of one number $v$ in a second group of length $c$, all other parameters being zero. Here $a,b,c,d$ are positive integers, $ab,cd\le n$ and $0<u,v<1$. The two equations then become
\begin{equation}\label{powers}
       (1-uZ^a)^b+(1-vZ^c)^d=1,\qquad (1-u)^b+(1-v)^d=1.
\end{equation}
Fix $1\le\ell\le n$. Among all solutions at the largest radius, one of this form minimises $D_\ell$ and one maximises $D_\ell$. The choices may depend on $\ell$ and on which extreme we seek.
\end{lemma}

\begin{proof}
\step{Choose the radius before the coefficient.}We have
\[
                    z^n D(1/z)=z^n+\sum_{\ell=1}^n D_\ell z^{n-\ell}.
\]
Indeed, $a_i\lfloor n/a_i\rfloor\le n$. On the closed parameter cube the continuous coefficients satisfy $|D_\ell|\le M$ for some $M$. A root with $|z|\ge1$ therefore satisfies $|z|^n\le nM|z|^{n-1}$. We can restrict the radius to a closed bounded interval with lower endpoint $\cos(\pi/n)>0$. The equations are continuous there, so a largest radius exists. At this radius the set of solutions is compact. Fix $\ell$ and choose either extreme value of $D_\ell$ on this set.

Call $1-G_i(1)$ the mass of group $i$. It is positive precisely when some parameter in the group is positive. If only one group had positive mass, the second equation would require $t_{i\nu}Z^{a_i}=1$, impossible on our ray. In particular no parameter can be one, since its group would have mass one.

\step{Three different groups.}We have three real constraints. We shall use three variables, first asking whether we can solve for them at a slightly larger radius. If we cannot, we gain room to move at the present radius. Among the solutions giving the chosen value of $D_\ell$ take one with as few positive parameters as possible. If there are at least three groups of positive mass, choose one positive parameter in each of three such groups. With the others fixed, \eqref{conditions} gives three real affine equations in these parameters. They are the first equation and the real and imaginary parts of the second. If their coefficient matrix were invertible, it would remain so for $r$ slightly larger. By continuity of the inverse the new solution would still have its three entries strictly between zero and one. This contradicts the choice of the radius. Indeed, we maximised the radius over all solutions of \eqref{conditions} before choosing the value of $D_\ell$.

At the fixed radius take a nonzero direction in the kernel of this singular system. No product involves two moving parameters. Hence $D_\ell$ varies affinely on the line. An affine function with an interior extreme is constant. We may continue to the first face of the cube. An entry cannot reach one, so one vanishes. This contradicts minimality.

\step{Two parameters from one group.}We have reduced the problem to two groups. Suppose we vary unequal positive parameters $x,y$ in a group of length $a$ and a positive parameter $w$ in the other group, of length $c$. The factor
\[
 (1-xW^a)(1-yW^a)=1-(x+y)W^a+xyW^{2a}
\]
suggests a change of variables. Put $s_1=x+y$ and $s_2=xy$. Write $A(W)$ and $B(W)$ for the products of the fixed factors in the two groups. Thus
\[
 D(W)=A(W)(1-s_1W^a+s_2W^{2a})+B(W)(1-wW^c)-1.
\]
Write $L(W)=(-A(W)W^a,A(W)W^{2a},-B(W)W^c)$ and $g(W)=1-A(W)-B(W)$. The system is
\[
 \begin{pmatrix}L(1)\\ \re L(Z)\\ \im L(Z)\end{pmatrix}
 \begin{pmatrix}s_1\\s_2\\w\end{pmatrix}
 =\begin{pmatrix}g(1)\\ \re g(Z)\\ \im g(Z)\end{pmatrix}.
\]
A nonzero motion in the kernel must change $w$. If $\Delta w=0$, the rows at $1$ and $Z$ give
\[
 \Delta s_1=\Delta s_2,\qquad \Delta s_1=Z^a\Delta s_2 .
\]
Indeed, $A(1)$ and $A(Z)$ are nonzero since all parameters are less than one and the ray is unmarked. As $Z^a\ne1$, the direction would be zero.

This observation tells us what to minimise. We may reach $x=y$ before an entry vanishes. We therefore arrange that even a small change of mass in one direction is impossible. Keep the two groups, the radius and the chosen coefficient fixed. Minimise the first mass on this compact set of solutions. This maximises the other mass as their sum is one. If either group still has an unequal positive pair, choose $x,y$ there and $w$ in the other group as above.

Since $s_1^2-4s_2=(x-y)^2>0$, small changes of $s_1,s_2$ give two distinct roots of $\xi^2-s_1\xi+s_2=0$ in $(0,1)$. Thus all three variables are free to vary locally. An invertible matrix would again allow a larger radius. Take a nonzero direction in its kernel. The coefficient $D_\ell$ is affine along the line and hence constant near our point, by extremality. The mass $1-B(1)(1-w)$ therefore changes in both directions, since $B(1)>0$. This contradicts its extreme value. Hence in each group all positive parameters are equal.
\end{proof}

If the second group has a single positive parameter, we are back to a chord. Indeed, for $d=1$ the second equation of \eqref{powers} gives $v=(1-u)^b$. Substitution gives
\[
           (1-uZ^a)^b=(1-u)^b Z^c .
\]
Hence $T=(1-uZ^a)/(1-u)$ gives
\begin{equation}\label{generic}
      1=uZ^a+(1-u)T,\qquad T^b=Z^c,\qquad ab,c\le n.
\end{equation}
We will obtain precisely this kind of chord, possibly after interchanging the groups.

Put $U=Z^a$ and $V=Z^c$. Why try a root of $UV$? When $b,d\ge2$, a root of $V$ may miss our goal. In Figure~\ref{sight} with $b=2$, the upper square root of $V$ gives a crossing at about $0.981$, that of $UV$ at about $1.178$. If $U$ lies below the axis it turns $V$ clockwise. Moreover, $UV=Z^{a+c}$ uses an available length, since $a,c\le n/2$. We can exploit any crossing strictly to the right of $1$.

\begin{prop}\label{push}
On an unmarked ray let $z=r\ee^{\ii\theta}$, $r>0$, $Z=1/z$. Let $a,b,c$ be positive integers with $ab\le n$ and $a+c\le n$. Suppose $U=Z^a$ and a root $T$ of $T^b=Z^{a+c}$ are on opposite sides of the real axis and $[U,T]$ meets it to the right of $1$. Then \eqref{conditions} has a solution on the same ray at a radius $r'>r$.
\end{prop}

\begin{proof}
Conjugate $Z,U,T$ together if necessary. Write $U=r^{-a}\ee^{-\ii x}$ and $T=r^{-(a+c)/b}\ee^{\ii\delta}$ with $0<x,\delta<\pi$. By \eqref{cross} the crossing lies to the right of $1$ exactly when
\begin{equation}\label{better}
       r^{(a+c)/b}\sin x+r^a\sin\delta<\sin(x+\delta).
\end{equation}
The left side increases strictly with $r$ and at $r=1$ it exceeds the right side. Hence equality holds at some $r'>r$. In the orientation just chosen put
\[
             Z'=(r/r')Z,\qquad T'=(r/r')^{(a+c)/b}T .
\]
Then $(T')^b=(Z')^{a+c}$ and the new chord passes through $1$. Thus $1=\lambda (Z')^a+(1-\lambda)T'$ with $0<\lambda<1$, so
\[
       (1-\lambda (Z')^a)^b=(1-\lambda)^b(Z')^{a+c}.
\]
If we used conjugation, conjugate this equality back. To read off the weights, write the resulting polynomial as
\[
           D(W)=(1-\lambda W^a)^b-(1-\lambda)^b W^{a+c}.
\]
It vanishes at $1$ and at the reciprocal of the new point on our ray. It uses $b$ copies of $\lambda$ at length $a$ and one copy of $(1-\lambda)^b$ at length $a+c$. Both groups are available since $ab,a+c\le n$. Set all remaining parameters to zero.
\end{proof}

\section{Comparing points on a logarithmic spiral}\label{spirals}
Take $U$ below the real axis and $T$ above it. Continue the line $U,1$ beyond $1$. Its direction is $1-U$. To make the chord cross the axis farther to the right, the ray from $1$ to $T$ has to turn clockwise from this direction. Thus we want
\begin{equation}\label{angles}
                   \Arg(T-1)<\Arg(1-U).
\end{equation}
Indeed, with $\Arg U=-x$ and $\Arg T=\delta$ as before,
\[
 \frac{\im\big((1-U)\overline{(T-1)}\big)}{|U||T|}
  =\sin(x+\delta)-\frac{\sin x}{|T|}-\frac{\sin\delta}{|U|}.
\]
Both angles in \eqref{angles} lie in $(0,\pi)$. Thus the left side is positive exactly when \eqref{angles} holds. The right side is positive exactly when \eqref{better} holds. We take $\Arg$ in $(-\pi,\pi]$.

How does taking a root change the angle seen from $1$? Let $w=\rho\ee^{\ii h}$ with $0<h<\pi$ and take $w_{1/2}=\sqrt\rho\,\ee^{\ii h/2}$. Then
\[
                     \frac{w-1}{w_{1/2}-1}=w_{1/2}+1 .
\]
The right side lies above the axis. Since $\Arg(w-1)$ and $\Arg(w_{1/2}-1)$ both lie in $(0,\pi)$, their difference lies in $(-\pi,\pi)$ and must be positive.

The same question for other powers suggests varying the exponent. For $0<t\le1$ the point $\rho^t\ee^{\ii th}$ has both its log modulus and its angle multiplied by $t$. Their ratio $k=\log\rho/h$ stays fixed. Letting the angle vary, we are thus led to the spiral $w=\ee^{(k+\ii)h}$. For any real $k$ put
\begin{equation}\label{cot}
 f_k(h)=\cot\Arg(\ee^{(k+\ii)h}-1)
                   =\frac{\cos h-\ee^{-kh}}{\sin h}.
\end{equation}
This increases strictly with $k$, decreases strictly with $h$ and tends to $k$ as $h\downarrow0$. For the decrease put
\[
 G(h)=\ee^{kh}(\cos h-k\sin h),\qquad
 G'(h)=-(1+k^2)\ee^{kh}\sin h.
\]
Thus $G(h)<G(0)=1$ for $0<|h|<\pi$, and $f'_k(h)=(G(-h)-1)/\sin^2 h<0$. Since the cotangent decreases on $(0,\pi)$, we get a smaller angle at $1$ by decreasing $h$ and increasing $k$.

A sum of powers will appear when we factor a difference of powers in Section~\ref{improve}. We shall need to know how far out their weighted average can lie. Measure each radius relative to the spiral in the same direction. For $w\ne0$ put
\[
                   \calR_k(w)=|w|\ee^{-k\Arg w}.
\]
At argument $h$ the spiral has radius $\ee^{kh}$. Thus $\calR_k(w)$ is $1$ on the spiral for $-\pi<h<\pi$ and exceeds $1$ farther out on the same ray.

\begin{lemma}\label{averages}
Take nonzero points $z_j$ with arguments in an interval of length less than $\pi$ contained in $(-\pi,\pi)$. For any average $M$ with positive weights we have $M\ne0$ and
\[
                 \calR_k(M)\le\max_j\calR_k(z_j).
\]
The inequality is strict if two of the arguments differ.
\end{lemma}

\begin{proof}
Project onto the middle ray of the sector. All projections are positive, so $M\ne0$. By convexity $\eta=\Arg M$ lies in the same interval. Rotate by $-\eta$ to put $M$ on the real axis. Every linear function $L(s,t)=s-ct$ of the real and imaginary parts now has value $|M|$ at the average. Which $c$ should we use? On the spiral through $1$ the value is $\ee^{kh}(\cos h-c\sin h)$. For a maximum at $h=0$ its derivative $k-c$ there must vanish. With $c=k$ we recover $G(h)\le1$. For $h=\Arg z_j-\eta$ we have $|h|<\pi$ and
\[
 \re\big((1+\ii k)\ee^{-\ii\eta}z_j\big)
       =\ee^{k\eta}\calR_k(z_j)G(h)\le\ee^{k\eta}\calR_k(z_j).
\]
Average and divide by $\ee^{k\eta}$. If two arguments differ, at least one $h$ is nonzero and the corresponding inequality is strict.
\end{proof}

\section{Moving the crossing to the right of one}\label{improve}
\begin{figure}[htbp]
\centering
\begin{tikzpicture}[font=\small,>=Stealth]
\begin{scope}[scale=2.8]
\coordinate (O) at (0,0);
\coordinate (H) at (.1400905,1.185611);
\coordinate (T) at (.493515,1.409286);
\fill[sea!5] (0,0)-- plot[domain=0:83.2612,samples=60,variable=\h] (\h:{exp(.12193276*rad(\h))})--cycle;
\draw[->,faint] (-.13,0)--(1.63,0);
\draw[->,faint] (0,-.12)--(0,1.56);
\draw[sea,thick] plot[domain=0:97,samples=60,variable=\h] (\h:{exp(.12193276*rad(\h))});
\draw[slate,thick] (O)--(H);
\draw[redink,densely dashed,thick] (O)--(T);
\draw[redink] (.39,0) arc(0:70.70:.39);
\draw[slate] (.76,0) arc(0:83.26:.76);
\node[redink] at (33:.49) {$\delta$};
\node[slate] at (42:.86) {$\alpha$};
\fill[sea] (.384172,1.097047) circle (.72pt);
\fill[slate] (O) circle (.62pt) node[below left] {$0$};
\fill[slate] (H) circle (.74pt) node[above,yshift=2pt] {$H$};
\fill[redink] (T) circle (.74pt) node[above right] {$T$};
\fill (1,0) circle (.62pt) node[below] {$1$};
\node[sea,right] at (1.01,.60) {$\ee^{(k+\ii)h}$};
\node at (.74,-.45) {Viewed from $0$};
\end{scope}
\begin{scope}[xshift=7.5cm,yshift=1.38cm,scale=2.21]
\coordinate (U) at (1.537443,-.741007);
\coordinate (H) at (.1400905,1.185611);
\coordinate (T) at (.493515,1.409286);
\draw[->,faint] (-.18,0)--(2.1,0);
\fill[redink!7] (1,0)--(T)--(U)--cycle;
\draw[slate,line width=.9pt] (U)--(H);
\draw[redink,line width=1.05pt] (U)--(T);
\draw[faint,dashed] (1,0)--(T);
\draw[->,faint] ($(1,0)+(125.953:.62)$) arc(125.953:109.768:.62);
\fill[slate] (H) circle (.91pt) node[left] {$H$};
\fill[redink] (T) circle (.91pt) node[above right] {$T$};
\fill[slate] (U) circle (.91pt) node[right] {$U$};
\fill (1,0) circle (.84pt) node[below left,inner sep=2pt] {$1$};
\fill[redink] (1.177698,0) circle (.84pt) node[above right,inner sep=2pt] {$\xi$};
\node at (.95,-1.194) {Viewed from $1$};
\end{scope}
\end{tikzpicture}
\caption{Let $\alpha=\Arg H$ and $\delta=\Arg T$. The intermediate point on the spiral in the left panel is $|H|^{\delta/\alpha}\ee^{\ii\delta}$. Moving from $H$ along the spiral to this dot and then out to $T$ turns the direction from $1$ clockwise both times. On the right the dashed segment gives the final direction. The upper square roots of $V$ and $UV$ give crossings at $0.980984$ (to six decimals) and $\xi\simeq1.177698$, respectively. Here $n=4$, $(a,b,c,d)=(2,2,1,2)$, $u=8/13$, $v=1/13$ and $z\simeq-0.746239-0.170451\ii$ is the root in the lower half-plane of $169z^3+143z^2-64z-64=0$. Substitution in \eqref{powers} gives this cubic after removing $z-1$.\,\textit{Drawn in TikZ with AI assistance.}}\label{sight}
\end{figure}
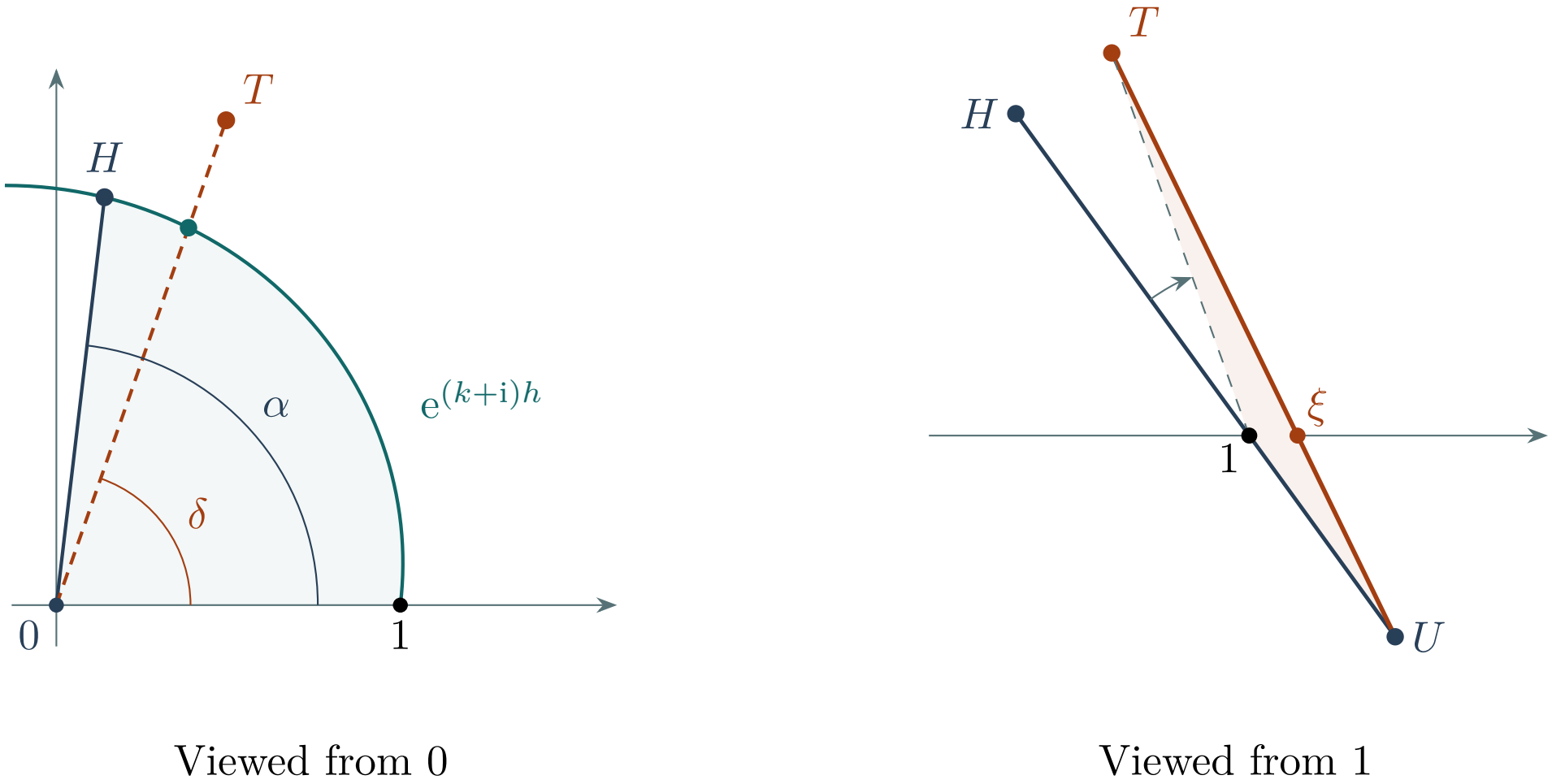

Suppose \eqref{powers} holds on our unmarked ray, with $ab,cd\le n$, $b,d\ge2$, $0<u,v<1$ and $r\ge\cos(\pi/n)$. We shall construct a chord as in Proposition~\ref{push}. Put $U=Z^a$, $V=Z^c$ and
\[
 X=1-uU,\qquad Y=1-vV,\qquad s_0=1-u,\qquad t_0=1-v.
\]
Then $X^b+Y^d=1=s_0^b+t_0^d$. Write $H=X/s_0$ and $J=Y/t_0$. We want to replace $H$ by a root $T^b=UV$. Since
\[
                    H-1=\frac{u}{s_0}(1-U),
\]
$H$ lies on the continuation of $[U,1]$ beyond $1$. Figure~\ref{sight} shows how we can move the crossing to the right. At zero we want $T$ to make a smaller angle than $H$. We also want $T$ outside the spiral through $H$. Together these conditions give the desired comparison at $1$ by \eqref{cot}.

The ray is unmarked and $2a,2c,a+c\le n$. Hence $U,V$ are nonreal and $UV$ is not positive real. We shall also need $|U|,|V|\le2$. For $n=3$ this follows from $a=c=1$ and $r\ge1/2$. For $n\ge4$ the point $\pi/n$ lies $4/n$ of the way from zero to $\pi/4$. The function $\log\sec t$ has second derivative $\sec^2 t>0$, so its graph lies below the chord joining these endpoints. Hence
\[
  \log\sec(\pi/n)\le(4/n)\log\sec(\pi/4)=(2/n)\log 2.
\]
Thus $\log|U|=-a\log r\le(2a/n)\log2\le\log2$, and likewise for $V$.

Let $S_m(w)=1+w+\cdots+w^{m-1}$. Since $(1-Y)/(1-t_0)=V$, factoring both differences of powers gives
\begin{equation}\label{HB}
  H^b=\frac{1-Y^d}{1-t_0^d}=VM,\qquad M=\frac{S_d(Y)}{S_d(t_0)}.
\end{equation}
Now compare $H^b=VM$ with $T^b=VU$. Cancelling $V$ gives $(T/H)^b=U/M$, so we must compare $U$ with $M$. Since $Y=t_0J$,
\[
              M=\frac{\sum_{j=0}^{d-1}t_0^jJ^j}{\sum_{j=0}^{d-1}t_0^j}.
\]
Thus Lemma~\ref{averages} will apply if we can keep these powers in one sufficiently narrow sector.
Write the arguments as follows, with $\psi$ defined whenever $M\ne0$.
\[
 x=-\Arg U,\quad \beta=\Arg V,\quad \alpha=\Arg X,\quad
 y=\Arg Y,\quad \psi=\Arg M.
\]

Provided $M\ne0$, the identity $UV=UH^b/M$ gives an argument $b\alpha-x-\psi$ of $UV$. If we can make it positive, the least positive argument is no larger. Dividing by $b$ then gives the angle of the desired root.

\begin{lemma}\label{rootchoice}
We can order the groups and, if necessary, conjugate so that $\im X>0$, $d|y|<\pi$ and the root of $T^b=UV$ with least positive argument $\delta$ satisfies
\begin{equation}\label{turn}
       0<\delta<\alpha<\pi,\qquad b\delta\le b\alpha-x-\psi .
\end{equation}
\end{lemma}

\begin{proof}
\step{Keeping the powers of $Y$ in one sector.}We need $Y=1-vV$ close enough to $1$ to control all $d$ powers. Since $|V|\le2$, it suffices to control $dv$. To do so, order the groups so that $t_0^d\ge1/2$ and conjugate if necessary to have $\im X>0$, hence $0<x<\pi$. Now $2v\le dv\le-d\log t_0\le\log2<1$. The disk of centre $1$ and radius $2v$ contains $Y$. Viewed from zero its two tangents make angles $\pm\arcsin(2v)$ with the axis. Thus $|y|\le\arcsin(2v)\le\pi v$ by convexity of the arcsine on $[0,1]$, giving $d|y|<\pi$. We only used $t_0^d\ge1/2$ to obtain this last inequality.

By \eqref{HB}, $M$ is an average of $J^j$ with weights proportional to $t_0^j$, $0\le j<d$. Since $0<d|y|<\pi$, these powers lie in a sector of width less than $\pi$. Thus $M\ne0$ and the angle $\psi$ lies strictly between $0$ and $dy$. Also $1-Y=vV$, so $\beta$ and $\psi$ have opposite signs. Hence $\Arg(X^b)=\beta+\psi$. In particular
\[
                   b\alpha-\psi=\beta+2\pi\ell,\qquad \ell\in\Z,\quad \ell\ge0,
\]
where $\ell\ge0$ since $b\alpha-\psi>-\pi$. Subtracting $x$ gives an argument of $UV$. We want a positive one. Zero is excluded because $UV$ is not positive real. If $b\alpha-\psi-x<0$, every positive argument exceeds it, contrary to the bound we seek. Can the other order help?

\step{Choosing the order.}Suppose $b\alpha-\psi<x$. Then $\ell=0$ since $x<\pi$. Now $0<b\alpha=\beta+\psi<\pi$, so $X^b$ lies above the real axis and $Y^d=1-X^b$ below it. As $d|y|<\pi$, this gives $y<0$. Hence $\psi<0$ and $0<\beta<x$.

Interchange the groups and conjugate. Denoting the new quantities by primes, we have
\[
 x'=\beta,\quad \beta'=x,\quad \alpha'=-y,\quad y'=-\alpha,\quad
 b'\alpha'=d|y|<\pi,\quad d'|y'|=b\alpha<\pi .
\]
In particular $\im X'>0$. Compute $M'$ and $\psi'$ in this order. The same argument with \eqref{HB} gives $b'\alpha'-\psi'\ge\beta'=x>x'$. The inequality $(t_0')^{d'}\ge1/2$ can fail after the interchange. We only need $d'|y'|<\pi$.

\step{Counting whole turns.}Drop the primes. Let $b\delta$ be the least positive argument of $UV$. Thus $0<b\delta<2\pi$, and $T=|UV|^{1/b}\ee^{\ii\delta}$ has principal argument $\delta$ since $b\ge2$. For some integer $j\ge0$ we have
\[
             b\alpha-x-\psi=b\delta+2\pi j.
\]
This explains the inequality in \eqref{turn}. We still have to show $\delta<\alpha$.

Could $\delta\ge\alpha$? Then $\psi\le-x<0$, so $y<0$ and $X^b=1-Y^d$ lies above the axis. Since $b\alpha\le b\delta<2\pi$, we have $0<\alpha<b\alpha<\pi$. Now $X$ and $X^b$ lie on the same spiral, with parameter $\log|X|/\alpha$. By \eqref{cot},
\[
  \pi-x=\Arg(X-1)<\Arg(X^b-1)=\pi+dy .
\]
This gives $-x<dy<\psi$, a contradiction.
\end{proof}

\begin{lemma}\label{improvement}
Keep the order and the root of Lemma~\ref{rootchoice}. Then $T$ lies farther from zero than the point at angle $\delta$ on the spiral through $H$. More precisely,
\begin{equation}\label{target}
              \frac{\log|T|}{\delta}>k,\qquad k=\frac{\log|H|}{\alpha}.
\end{equation}
\end{lemma}

\begingroup\setlength{\abovedisplayskip}{5pt}\setlength{\belowdisplayskip}{5pt}\setlength{\abovedisplayshortskip}{2pt}\setlength{\belowdisplayshortskip}{4pt}
\begin{proof}
We have to prove $\calR_k(T)>1$. If $k\le0$, then $|1-X|>1-|X|\ge1-s_0$ since $X$ is nonreal. Thus $|U|>1$. Since $U,V$ are powers of the same $Z$, also $|V|>1$ and $|T|>1$, which proves \eqref{target} in this case.

\step{Removing the root.}Suppose $k>0$. By \eqref{HB}, \eqref{turn} and $|H|=\ee^{k\alpha}$,
\[
  \calR_k(T)^b=\frac{|U|}{|M|}\ee^{k(b\alpha-b\delta)}
       \ge\frac{|U|}{|M|}\ee^{k(x+\psi)}
       =\frac{\calR_k(U)}{\calR_k(M)} .
\]
We want $\calR_k(M)<\calR_k(U)$. Since $d|y|<\pi$, we have $\Arg J^j=jy$ and hence $\calR_k(J^j)=\calR_k(J^d)^{j/d}$ for $0\le j\le d$. Lemma~\ref{averages} gives
\[
 \calR_k(M)\le\max_{0\le j<d}\calR_k(J^d)^{j/d}\le\max\{1,\calR_k(J^d)\}.
\]

\step{Reducing to two powers.}It now suffices to prove
\[
           \calR_k(U)>\max\{1,\calR_k(J^d)\}.
\]
To compare $U$ with $J^d$ we use their common form. In fact $U=(1-X)/(1-s_0)$ and $J^d=(1-X^b)/(1-s_0^b)$. Both expressions equal $1$ when $X$ is replaced by $s_0$. To compare them from this common starting point, follow $w=s_0\ee^{(k+\ii)h}$ for $0\le h\le\alpha$. Expanding $|1-w^m|^2/|w|^m$ gives the sum of an angular term $2(1-\cos(mh))$ and a radial term $(1-|w|^m)^2/|w|^m$. Call these $C_m$ and $P_m$. For $m=1,b$ put
\[
 F_m(h)=\frac{2}{1+k^2}\log\calR_k\left(\frac{1-w^m}{1-s_0^m}\right),
 \quad C_m=4\sin^2(mh/2),\quad P_m=\frac{(1-|w|^m)^2}{|w|^m}.
\]
We define $F_m$ wherever $1-w^m\ne0$. Thus $F_m(0)=0$ and we want $F_1(\alpha)>\max\{0,F_b(\alpha)\}$. We first differentiate on any interval where $1-w^m$ avoids $(-\infty,0]$. Below we check this condition along the whole path, even if $w^b$ makes a full turn. On such an interval we may use $\log\calR_k(z)=\re((1+\ii k)\log z)$.
Here $(1+\ii k)(k+\ii)=\ii(1+k^2)$. Hence
\begin{equation}\label{spiralderivative}
 F_m'=\frac{2m\im w^m}{|1-w^m|^2}=\frac{C_m'}{C_m+P_m}.
\end{equation}
In particular $F_1$ increases strictly.

\step{Before a full turn.}Until $bh$ reaches $2\pi$ we can compare derivatives. For $0<h<2\pi/b$, neither $w$ nor $w^b$ is positive real. We shall show $F_b^\prime<F_1^\prime$. On $(0,\pi)$ the function $x\cot x$ has negative derivative since $\sin x\cos x<x$. Hence
\[
 \frac{C_b'}{C_b}=b\cot(bh/2)<\cot(h/2)=\frac{C_1'}{C_1}.
\]
Also $C_b'\le b^2C_1'$ since $|\sin(bh)|\le b\sin h$ (expand $\ee^{2\ii bh}-1$ as a difference of powers), and $P_b\ge b^2P_1$ since $S_b(|w|)\ge b|w|^{(b-1)/2}$ by the arithmetic-geometric mean inequality. Adding $C_b'C_1<C_1'C_b$ and $C_b'P_1\le C_1'P_b$ gives $F_b'<F_1'$. This proves the desired comparison if $\alpha<2\pi/b$.

\step{If a full turn occurs.}Suppose $h_0=2\pi/b\le\alpha$, so $b\ge3$. Just after $h_0$, $b\cot(bh/2)$ is arbitrarily large. We can no longer compare the derivatives as before. But $F_1$ keeps increasing. It suffices to bound $F_b$ on every turn by a number smaller than $F_1(h_0)$.

If $P_m$ were constant, \eqref{spiralderivative} would integrate to $\log(1+C_m/P_m)$. This suggests comparing the two ratios first.

At the first return we have
\[
  \frac{C_1(h_0)}{P_1(0)}
   =4b^2\sin^2(\pi/b)\,\eta,\qquad \eta=\frac{s_0}{(bu)^2}.
\]
The chord of the sine curve on $[0,\pi/3]$ gives $b\sin(\pi/b)\ge3\sqrt3/2$. This gives the constant $27$. Since $\alpha\ge h_0$, $|X|>s_0$ and $|1-X|=u|U|\le2u$, we have
\[
 27\eta\le\frac{C_1(h_0)}{P_1(0)}
 \le \frac{4|X|\sin^2(\alpha/2)}{u^2}
 \le\frac{|1-X|^2}{u^2}\le4.
\]

To bound $1/P_b$ in the same units we need an upper bound on $|X|^b$. Expand $1-(1-vV)^d$ and use $|V|\le2$ and $(1+2v)(1-v)^2\le1$. Then
\[
 |X|^b=|1-Y^d|\le(1+2v)^d-1\le t_0^{-2d}-1.
\]
Now $1-t_0^d=s_0^b$ and $t_0^d=uS_b(s_0)$. Since $S_b(s_0)^2\ge b^2s_0^{b-1}$ by the arithmetic-geometric mean inequality,
\[
 t_0^{-2d}-1=\frac{s_0^b(1+t_0^d)}{u^2S_b(s_0)^2}
 \le 2\eta\le\frac8{27}<\frac13 .
\]
Thus $|w|^b\le |X|^b<1/3$ throughout. Both $1-w$ and $1-w^b$ stay in the right half-plane, so \eqref{spiralderivative} holds even across a full turn. Both $P_m$ decrease as $|w|$ increases below one.

For $m=1$ we can hold $P_1$ at its initial value to get a lower bound, since $C_1'\ge0$ up to $h_0<\pi$. Thus
\[
 F_1(h_0)\ge\int_0^{h_0}\frac{C_1'(h)}{C_1(h)+P_1(0)}\,\mathrm dh
 =\log\left(1+\frac{C_1(h_0)}{P_1(0)}\right).
\]

For $m=b$ the numerator $C_b'$ changes sign. Differentiate the proposed bound instead. We get
\[
 \frac{\mathrm d}{\mathrm dh}\log(1+C_b/P_b)
 =F_b'-\frac{C_bP_b'}{P_b(C_b+P_b)}\ge F_b'.
\]
Since both functions start at zero, $F_b(h)\le\log(1+C_b/P_b)$. On every turn,
\[
 \frac{C_b}{P_b}\le\frac{4|w|^b}{(1-|w|^b)^2}
 \le\frac{4\cdot2\eta}{(1-1/3)^2}=18\eta .
\]
Combining these estimates gives
\[
 F_b(\alpha)\le\log(1+18\eta)<\log(1+27\eta)\le F_1(h_0).
\]
Since $F_1$ is strictly increasing, $F_1(\alpha)>\max\{0,F_b(\alpha)\}$ in both cases. This gives $\calR_k(U)>\calR_k(M)$ and hence $\calR_k(T)>1$.
\end{proof}
\par\endgroup\par\enlargethispage{1.1\baselineskip}

\begin{prop}\label{onepower}
Let $r\ge\cos(\pi/n)$ be the largest radius in \eqref{conditions} on an unmarked ray. If \eqref{powers} holds there with $ab,cd\le n$ and $0<u,v<1$, then at least one exponent is one. Thus \eqref{generic} holds in a suitable order of the groups.
\end{prop}

\begin{proof}
If both exponents were at least two, we could apply Lemmas~\ref{rootchoice} and~\ref{improvement}. In the order and orientation of the first lemma, $\delta<\alpha$ and $k_T=\log|T|/\delta>k$. By \eqref{cot},
\[
 \cot\Arg(T-1)=f_{k_T}(\delta)>f_k(\delta)>f_k(\alpha)=\cot\Arg(H-1).
\]
Both angles lie in $(0,\pi)$. Hence $\Arg(T-1)<\Arg(H-1)=\Arg(1-U)$. By \eqref{angles} this is the crossing required in Proposition~\ref{push}. Since $ab\le n$ and $a+c\le n$, that proposition gives a larger radius, a contradiction. Taking $d=1$ gives \eqref{generic}.
\end{proof}

\section{Which chord gives the largest radius?}\label{fareysection}
We know that one endpoint is $Z^a$ and the other is a root of $Z^c$. Why should the integers come from neighbouring fractions? We can answer this by testing every chord at the proposed~radius~$r_*$.

\begin{lemma}\label{compare}
Fix an unmarked ray and its radius $r_*$ from \eqref{radial}. For $z=r\ee^{\ii\phi}$ on the ray, $r>0$, put $Z=1/z$. Suppose $1$ belongs to the open segment with endpoints $Z^a,T$, where $T^b=Z^c$ and the positive integers $a,b,c$ satisfy $ab,c\le n$. Then $r\le r_*$.

Write $1=uZ^a+(1-u)T$. If $r=r_*$, then, with $q<s$ as in Theorem~\ref{main} and $\tau$ as in \eqref{make},
\[
        (a,b,c,u)=(q,m,s,\tau)
        \quad\text{or, if }m=1,\quad
        (a,b,c,u)=(s,1,q,1-\tau).
\]
\end{lemma}

\begin{proof}
If $Z^a$ were positive real, we would have $\ee^{\ii a\phi}=1$. If $T$ were positive real, then so would $T^b=Z^c$. Both possibilities are excluded. If one endpoint were real, the chord through $1$ would have two negative real endpoints. Hence the endpoints are on opposite sides of the axis.

In Theorem~\ref{main} we chose $\theta$ so that the smaller Farey denominator came first. Here we want $Z^a$ below the real axis. Conjugate if necessary, so $\phi$ may be $\theta$ or $2\pi-\theta$. Take $0<\phi<2\pi$ in this orientation and write
\[
  Z^a=r^{-a}\ee^{-\ii x},\quad T=r^{-c/b}\ee^{\ii y},\qquad
  x=a\phi-2\pi p',\quad by=2\pi J-c\phi,\qquad 0<x,y<\pi .
\]
The integers $p^\prime,J$ record the turns. In particular we have put no restriction on the choice of $b$th root of $Z^c$ except that it lies above the axis.

\step{A test at the proposed radius.}For $t>0$ and $0<v<\pi$ set
\[
                    F(t,v)=\frac{\cos v-r_*^t}{\sin v}.
\]
At the actual radius $r$, \eqref{cross} reads $r^{c/b}\sin x+r^a\sin y=\sin(x+y)$. Expand the right side and divide by $\sin x\sin y$. We obtain
\[
       \frac{\cos x-r^a}{\sin x}
       +\frac{\cos y-r^{c/b}}{\sin y}=0 .
\] Since each quotient decreases strictly with the radius, it suffices to show
\begin{equation}\label{sign}
                  F(a,x)+F(c/b,y)\le0 .
\end{equation}
At fixed $v$ the function increases with $t$. At fixed $t/v$ it decreases with $v$ by \eqref{cot}, with $k=-t\log r_*/v$.

\step{The reference chord.}Write $l/e<h/f$ for the consecutive Farey fractions about $\phi/(2\pi)$ in the present orientation. Put
\[
   m_f=\lfloor n/f\rfloor,\quad m_e=\lfloor n/e\rfloor,\qquad
   (Q,x_0)=\frac{(e,e\phi-2\pi l)}{m_f},\quad
   (S,y_0)=\frac{(f,2\pi h-f\phi)}{m_e}.
\]
If $e<f$, then $m_f=1$ and $m_e=m$ since $e+f>n$. If $e>f$, then $m_f=m$ and $m_e=1$. Thus $(Q,x_0),(S,y_0)$ are $(q,A),(s/m,B)$ in one order or the other. Equation \eqref{radial} reads
\begin{equation}\label{balance}
                         F(Q,x_0)+F(S,y_0)=0.
\end{equation}

\step{The competing chord.}We know $p^\prime/a<\phi/(2\pi)<J/c$. Neither fraction can be strictly between the Farey neighbours since after reduction its denominator is at most $n$. Thus $p'/a\le l/e$ and $J/c\ge h/f$. The determinant $eh-fl=1$ gives
\[
 (p',a)=H(l,e)-K(h,f),\qquad (J,c)=L(h,f)-I(l,e)
\]
with integers $H,L\ge1$ and $K,I\ge0$. Indeed $H=ha-fp'$, $K=la-ep'$, $L=eJ-lc$ and $I=fJ-hc$. Write $\eta=Hm_f$ and $\kappa=Km_e$. Hence
\begin{align*}
 a&=\eta Q-\kappa S,& x&=\eta x_0+\kappa y_0,\\
 c&=Lm_e S-Im_f Q,& by&=Lm_e y_0+Im_f x_0 .
\end{align*}
In the second row we subtract a nonnegative quantity from $Lm_e S$ and add a nonnegative quantity to $Lm_e y_0$. Thus $(c/b)/y\le S/y_0$. The first row shows how much larger than $x_0$ the angle $x$ is.

\step{The left fraction agrees.}If $\kappa=0$, then $a=He$ and $b\le m_e$. Indeed $ab\le n$ implies $b\le\lfloor n/e\rfloor$. Thus $y\ge Lm_e y_0/b\ge y_0$. We also have $x=\eta x_0\ge x_0$ and $a/x=Q/x_0$. By the two monotonicity properties of $F$, $F(a,x)\le F(Q,x_0)$ and $F(c/b,y)\le F(S,y_0)$. This gives \eqref{sign}.

\step{The left fraction is smaller.}Suppose $\kappa\ge1$. The bound on $(c/b)/y$ no longer suffices to compare the right terms. For instance, take $n=5$, $\phi=6\pi/7$ and neighbours $2/5,1/2$. Then $(Q,x_0)=(5/2,\pi/7)$ and $(S,y_0)=(2,2\pi/7)$. For $(a,b,c,p',J)=(1,4,2,0,1)$ we get $\eta=\kappa=2$ and $x=6\pi/7$, $y=\pi/14$. A positive radius exists since $x+y<\pi$. With equal ratios and $y<y_0$, the right term increases from $F(S,y_0)\simeq-0.2598$ to $F(c/b,y)\simeq0.0962$.

We can still bound the right term by a number independent of $y$. Put $k=-S\log r_*/y_0$. Since $(c/b)/y\le S/y_0$, \eqref{cot} gives
\[
           F(c/b,y)\le f_k(y)<\lim_{h\downarrow0} f_k(h)=k .
\]
It will suffice to bound the left term by $-k$. For that we look for $f_{-k}(v)$, which contains $\ee^{kv}$. The factor is already present in $r_*^a=r_*^{\eta Q}/r_*^{\kappa S}$ if we put $v=\kappa y_0$.

Put $w=\eta x_0$, so $x=w+v<\pi$ and $w,v>0$. Since $\eta,\kappa\ge1$, the decrease at fixed ratio and \eqref{balance} give
\[
 F(\eta Q,w)+F(\kappa S,v)\le F(Q,x_0)+F(S,y_0)=0.
\]
Multiplying by $\sin w\sin v>0$ gives $\sin x\le r_*^{\eta Q}\sin v+r_*^{\kappa S}\sin w$. Divide by $r_*^{\kappa S}$ and substitute $w=x-v$. Then
\[
 \ee^{kv}\sin x\le r_*^a\sin v+\sin x\cos v-\cos x\sin v .
\]
Collect the two terms containing $\sin v$ on the left. This gives
\[
 (\cos x-r_*^a)\sin v\le(\cos v-\ee^{kv})\sin x .
\]
Both sines are positive. Dividing by their product yields
\[
 F(a,x)\le\frac{\cos v-\ee^{kv}}{\sin v}=f_{-k}(v)<-k.
\]
The last step uses \eqref{cot} at $-k$. Thus \eqref{sign} is strict even if $\eta=\kappa=1$.

\step{When do the radii agree?}Suppose now that $r=r_*$. Then $\kappa=0$ and both comparisons with \eqref{balance} have to be equalities. As $a/x=Q/x_0$, strict decrease at fixed ratio gives $x=x_0$. Thus $Hm_f=1$, so $H=m_f=1$ and $a=e$. At the other endpoint we have
\[
             F(c/b,y)\le F(Sy/y_0,y)\le F(S,y_0).
\]
Equality in the first inequality gives $(c/b)/y=S/y_0$, hence $I=0$. Equality in the second gives $y=y_0$. Consequently $b=Lm_e$, and $b\le m_e$ gives $L=1$, $b=m_e$ and $c=f$.

If $e<f$, these are the two endpoints of Section~\ref{construction} in the same order, with $b=m$. Since the convex combination giving $1$ is unique, $u=\tau$. If $e>f$, then $f=q$ and $m=m_f=1$. Here $b=m_e=1$ as well. Conjugating back to the orientation $q<s$ interchanges the endpoints of the chord, so $u=1-\tau$.
\end{proof}

\section{The boundary of the region}\label{finish}
\begin{proof}[Proof of Theorem~\ref{main}]
On an unmarked ray we have
\[
 \begin{aligned}
 r_*&\le \text{largest stochastic radius}\\
    &\le \text{largest substochastic radius}\\
    &\le \text{largest radius in \eqref{conditions}} .
 \end{aligned}
\]
Indeed, the matrix constructed from \eqref{make} in Section~\ref{construction} gives the first inequality, and every stochastic matrix is substochastic. Both matrix maxima exist by compactness. Take a substochastic maximiser of least order. Proposition~\ref{matrixpoly} gives the last inequality, and Lemma~\ref{two} gives the last maximum in the form \eqref{powers}. This radius is at least $\cos(\pi/n)$ by the regular $n$-gon. Proposition~\ref{onepower} therefore gives a chord \eqref{generic}. Lemma~\ref{compare} bounds its radius by $r_*$. Thus equality holds throughout. The segments and the marked rays follow from Section~\ref{construction}. In particular the answer for five states is $R_5(8\pi/7)\simeq0.909201$.

Suppose $n\ge4$. In an open Farey interval the solution of \eqref{radial} depends continuously on $\theta$, since every limit of solutions along a convergent sequence solves the same limiting equation, which has a unique solution. At the endpoint $p/q$ the angle $A$ tends to zero and $B$ tends to $2\pi/(mq)$. At $j/s$ the angle $B$ tends to zero and $A$ tends to $2\pi/s$. Here $s\ge3$ and $mq\ge3$. To see the latter, $q=1$ gives $mq=n$, $q=2$ gives $m\ge2$ and $q\ge3$ suffices by itself. The nonzero limiting sine in each case forces the radius to tend to one. 

Thus $R_n$ is continuous, also where the orientation changes. The origin is interior by the regular $n$-gon. At any positive radius strictly below $R_n(\theta)$ we can vary both radius and angle a little and stay in the set. Every outer endpoint is on the boundary since increasing its radius takes us outside. The set is closed by compactness, so these are all its boundary points.

For $n=3$ we already have the triangle and $[-1,1]$. For $0<\theta<2\pi/3$ we have $q=1,s=m=3$, and \eqref{radial} gives the side from $1$ to $\ee^{2\pi\ii/3}$ by \eqref{cross}. Indeed, rotate these endpoints by $-\theta$ and take $R=S=1$, $x=\theta$, $y=2\pi/3-\theta$ there. Conjugation gives the lower side. 

For the remaining nonreal rays the eigenvalues are $1,z,\bar z$. The trace is nonnegative, so $\re z\ge-1/2$. This gives exactly the third side. In particular the radius at angle $\pi$ is one, but the limit of the radii as $\theta$ tends to $\pi$ through nonreal directions is $1/2$. Every point of $[-1,-1/2]$ belongs to the boundary.
\end{proof}

\enlargethispage{1.35\baselineskip}
\subsection*{The polynomial on an arc}
We can now recover the polynomial description of each arc for $n\ge4$. Start with $z=R_n(\theta)\ee^{\ii\theta}$ in the orientation of \eqref{AB}. By \eqref{make},
\[
           (z^q-\tau)^m=(1-\tau)^m g^m=(1-\tau)^m z^{mq-s}.
\]
Multiplication by $z^s$ gives Ito's equation
\begin{equation}\label{ito}
               z^s(z^q-\tau)^m=(1-\tau)^m z^{mq},
        \qquad \tau=\frac{R_n(\theta)^q\sin B}{\sin(A+B)}.
\end{equation}
The two sides have a common factor $z^{\min(s,mq)}$, which we may cancel since $z\ne0$. For $(q,s,m)=(2,5,2)$ we divide by $z^4$ and recover $z(z^2-\tau)^2=(1-\tau)^2$, the equation for five states.

Taking the $m$th power loses our choice of root. In Section~\ref{construction} we selected $T=R_n(\theta)^{-s/m}\ee^{\ii B}$. Does $\tau$ take each value just once? Write $G$ for the left side minus the right side of \eqref{radial}. Since $G_r>0$, the implicit function theorem gives a continuously differentiable radius with derivative $-G_\theta/G_r$. Put $U=z^{-q}$ and $L=R_n'/R_n+\ii$. Then $U'=-qLU$ and $T'=-(s/m)LT$. Differentiate $1=\tau U+(1-\tau)T$ to obtain
\[
 \tau'(U-T)=\left(\frac{R_n'}{R_n}+\ii\right)
                   \bigl(q\tau U+(s/m)(1-\tau)T\bigr).
\]
The second factor is nonzero since the angle $A+B$ between $U$ and $T$ is smaller than $\pi$. Thus $\tau'$ is continuous and never vanishes on the open interval. From \eqref{ito} the endpoint values are $1$ and $0$, respectively, so $\tau$ decreases strictly.

\subsection*{A consequence for interpolation between two directions}
What can we recover from the directions alone? Take $3\le N\le n$ arguments $\phi_1<\cdots<\phi_N<\phi_1+2\pi$ with all gaps smaller than $\pi$, including the gap from $\phi_N$ to $\phi_1+2\pi$. Put $\phi_{i+N}=\phi_i+2\pi$. The rotated direction $\psi=\phi_i+\theta$ lies in one interval $\phi_j\le\psi<\phi_{j+1}$. The coefficients expressing $\ee^{\ii\psi}$ in the basis $\ee^{\ii\phi_j},\ee^{\ii\phi_{j+1}}$ form row $i$ of $B_\theta$. Put $w_j=\ee^{\ii\phi_j}$ and write $\ee^{\ii\psi}=\lambda_i w_j+\mu_i w_{j+1}$. Multiply by $\bar w_j$ and take imaginary parts to find $\mu_i$. Multiplying by $\bar w_{j+1}$ gives $\lambda_i$ in the same way. With indices modulo $N$,
\begin{equation}\label{interp}
 (B_\theta x)_i=
 \frac{\sin(\phi_{j+1}-\psi)x_j+\sin(\psi-\phi_j)x_{j+1}}
      {\sin(\phi_{j+1}-\phi_j)}.
\end{equation}
Write $\rho(B_\theta)$ for its spectral radius, the largest modulus of its eigenvalues. For $n\ge4$ the minimum of the spectral radius $\rho(B_\theta)$ is the optimal factor for a rotation in~\cite[Theorem~7.1]{VG}. To see the connection, let $P$ be a convex polygon with vertices $\ee^{\ii\phi_i}/x_i$, where $x_i>0$. Its gauge $V_P(w)=\inf\{t>0:w\in tP\}$ takes the value $x_i$ at $\ee^{\ii\phi_i}$. In fact
\[
  \ee^{\ii\psi}=\lambda_i x_j\frac{w_j}{x_j}+\mu_i x_{j+1}\frac{w_{j+1}}{x_{j+1}} .
\]
The two coefficients are nonnegative. Dividing by their sum puts the point on the edge between these vertices. Thus $V_P(\ee^{\ii\psi})=\lambda_i x_j+\mu_i x_{j+1}=(B_\theta x)_i$. The rotated $i$th vertex therefore needs a dilation by $(B_\theta x)_i/x_i$.

\begin{cor}\label{perron}
For $3\le N\le n$ take $N$ distinct unit vectors in cyclic order with successive angular gaps less than $\pi$, measured also from the last to the first. Rotate each by $\theta$ and express it in the two consecutive original unit vectors on either side, using the vector itself at a coincidence. The matrix $B_\theta$ of these rows, given by \eqref{interp}, satisfies $\rho(B_\theta)\ge1/R_n(\theta)$. Some choice of $N$ and directions attains equality unless $n=3$ and $\ee^{\ii\theta}=-1$. In this exception every choice gives spectral radius two.
\end{cor}

\begin{proof}
Put $B=B_\theta$ and $w_i=\ee^{\ii\phi_i}$. The sine rule gives $Bw=\ee^{\ii\theta}w$. Take $t>\rho(B)$. As in Lemma~\ref{full}, scaling by a positive column $x$ gives row sums $(Bx)_i/(tx_i)$ for the transformed $B/t$. To put them below one we need $tx-Bx>0$. Ask for the same difference in each entry, say $tx-Bx=\one$. This determines $x=(tI-B)^{-1}\one$ since $t$ is not an eigenvalue. Is $x$ positive? For large $t$ we have $x>0$ since $tx\to\one$. At a first zero entry as $t$ decreases, $x\ge0$ would imply $tx=\one+Bx\ge\one$, a contradiction. Thus $x>0$. With $E=\diag(x)$ the row sums of $E^{-1}BE/t$ are $(Bx)_i/(tx_i)<1$. Its eigenvalue $\ee^{\ii\theta}/t$ therefore gives $1/t\le R_n(\theta)$ by the substochastic bound in the proof of Theorem~\ref{main}, or by $1/t\le1$ on marked rays. Let $t$ decrease to $\rho(B)$.

On an unmarked ray use the directions from Lemma~\ref{ordered}. Put $r=R_n(\theta)$ and $E=\diag(|v_i|)$. Then $(E^{-1}PE/r)w=\ee^{\ii\theta}w$. Each row uses the same two consecutive directions as $B$. Their linear independence over $\R$ gives $B=E^{-1}PE/r$, so $\rho(B)=1/r$. For a root of unity of order $3\le q\le n$, take $q$ equally spaced directions. For $1$ take three, and for $-1$ with $n\ge4$ take four. In each case $B$ is a permutation matrix.

For $n=3$ and $\ee^{\ii\theta}=-1$ each opposite ray lies between the other two directions since all gaps are smaller than $\pi$. Thus $B$ has zero diagonal. The real and imaginary parts of $w$ are independent eigenvectors of eigenvalue $-1$. The trace is zero, so the third eigenvalue is $2$.
\end{proof}

\section{Does the largest radius determine the polynomial?}\label{equality}
On a fixed ray the radius determines one zero of $D$. Why should it determine every coefficient? The extra assertion in Lemma~\ref{two} allows us to test the largest and the smallest value of each coefficient on just two groups.

\begin{theorem}\label{unique}
Fix $n\ge3$ and a finite list of lengths from $1$ to $n$ containing each at least once, as in Section~\ref{opt}. On an unmarked ray use $q<s$ as in Theorem~\ref{main}, with $m,\tau$ given by \eqref{AB} and \eqref{make}. Among the solutions of \eqref{conditions} with $r=R_n(\theta)$ the entire polynomial is independent of the parameters. It is
\begin{equation}\label{uniqueD}
  D(W)=1-\sum_i\bigl(1-G_i(W^{a_i})\bigr)
       =(1-\tau W^q)^m-(1-\tau)^m W^s .
\end{equation}
\end{theorem}

\begin{proof}
Every list in the statement contains groups of lengths $q$ and $s$. Put $m$ copies of $\tau$ in the first and one copy of $(1-\tau)^m$ in the second, with all other parameters zero. The resulting polynomial is the right side of \eqref{uniqueD}. It vanishes at $1$ and, by \eqref{make}, at $Z=1/z$. Thus the given list attains $R_n(\theta)$.

The given list may have too few copies of some length to accommodate the products of Proposition~\ref{matrixpoly}. Append those copies with all parameters zero. The polynomial is unchanged, and the proof of Theorem~\ref{main} bounds the radius for this longer list by $r_*$. Thus the maximum is still $r_*\ge\cos(\pi/n)$. Start with a solution of the form \eqref{powers} at the maximum. Proposition~\ref{onepower} gives $d=1$ in a suitable order. Then $v=(1-u)^b$ and
\[
                D(W)=(1-uW^a)^b-(1-u)^bW^c .
\]
The chord in \eqref{generic} attains $r_*$ by the proof of Theorem~\ref{main}. Lemma~\ref{compare} gives $(a,b,c,u)=(q,m,s,\tau)$, except that for $m=1$ we may also have $(s,1,q,1-\tau)$. In the latter case the polynomial is $1-(1-\tau)W^s-\tau W^q$. Both cases give \eqref{uniqueD}.

Now take any solution at the maximum. Its coefficient $D_\ell$ lies between two extremes. By Lemma~\ref{two} each extreme is attained by a solution of the form just treated. Both equal the coefficient of $W^\ell$ on the right of \eqref{uniqueD}. This works for each $\ell=1,\ldots,n$ separately, and $D(0)=1$.
\end{proof}
\smallskip

Can the weights vary? Suppose there are two groups of length $s$. Each has room for only one factor since $2s>n$. Keep $m$ copies of $\tau$ at length $q$ and divide $(1-\tau)^m$ in any proportions between the two groups of length $s$. Set all remaining parameters to zero. The sum in \eqref{uniqueD} sees only the total $(1-\tau)^mW^s$ from these two groups.

Suppose $P$ is a stochastic matrix of smallest order having $z=R_n(\theta)\ee^{\ii\theta}$ as an eigenvalue on our unmarked ray. This is also the smallest order among substochastic matrices, by Lemma~\ref{full}. Indeed the two maximum radii agree by the proof of Theorem~\ref{main}. Proposition~\ref{matrixpoly} therefore gives $D(W)=\det(I-WP)$ in the form required by Theorem~\ref{unique}. Thus the characteristic polynomial at the least order $N$ is $x^N D(1/x)$, since $xI-P=x(I-P/x)$ for $x\ne0$. When $N=n$, multiplying \eqref{uniqueD} at $W=1/x$ by $x^n$ gives
\[
        \det(xI-P)=x^{n-mq}(x^q-\tau)^m-(1-\tau)^m x^{n-s}.
\]
Kirkland and \v Smigoc~\cite{KS} study stochastic matrices that realise a given reduced Ito polynomial. Here a single eigenvalue forces the polynomial at the least order. For $n\ge4$ this is the characteristic polynomial in~\cite[Theorem~6.1]{Toeplitz}. Theorem~\ref{unique} gives the identity already for the factors in \eqref{conditions}, whether or not they come from a matrix.

We can even read the least order from the chord. This argument also covers cancellation of leading terms in \eqref{uniqueD}. The smallest order $N$ realising the outer endpoint on this unmarked ray is $\max(mq,s)$. Indeed $N\ge3$ since the point is nonreal. The point is outermost also at order $N$, since $\Theta_N\subseteq\Theta_n$. Construct the chord of Section~\ref{construction} for order $N$, conjugating back if needed. Writing its endpoints as $Z^a$ and $T$ with $T^b=Z^c$, we have $ab,c\le N$. Apply Lemma~\ref{compare} at order $n$ to this very chord. Equality gives $\max(ab,c)=\max(mq,s)$ even when the ends are interchanged. Thus $N\ge\max(mq,s)$. The construction at order $n$ gives $N\le\max(mq,s)$.
\newpage

We return to our five states. On the ray through $\ee^{8\pi\ii/7}$ we have $q=2$, $s=5$ and $m=2$, so the coefficient of $W^5$ in $\det(I-WP)$ is $-(1-\tau)^2\ne0$. Hence we needed all five entries in Section~\ref{construction}. Every stochastic matrix of order five attaining the radius on this ray has characteristic polynomial
\[
                      x(x^2-\tau)^2-(1-\tau)^2 .
\]

\section*{Acknowledgements}
Vincent Ginis acknowledges support from the Research Foundation--Flanders (FWO) under grants G032822N and G0K9322N.

\section*{Use of generative artificial intelligence}
We were trying to find a proof of the \Karp\ theorem that avoids invariant polygons. After a lengthy discussion with generative AI, it suggested a proof. We revised and developed it in the course of our work with ChatGPT and Codex (OpenAI). We used these tools to try different arguments, to test individual steps and to search for counterexamples. We also used them to write and revise the text and the TikZ code for the figures. Checks included recalculating the examples, verifying the trigonometric step in Lemma~\ref{compare} symbolically and testing the chord comparison numerically on a finite set of rays for orders $3$ to $24$. We take full responsibility for the paper and its results.

\end{document}